\documentclass{amsart}
\usepackage{amssymb}
\usepackage{stmaryrd} 
\usepackage{amsmath} 
\usepackage{amscd}
\usepackage{amsthm}
\usepackage{amsbsy}
\usepackage[margin=1in]{geometry}
\usepackage{commath, longtable}
\usepackage{comment, enumerate}
\usepackage{geometry}
\usepackage[matrix,arrow]{xy}
\usepackage{hyperref}
\usepackage{mathrsfs}
\usepackage{color}
\usepackage{float}
\usepackage{mathtools,caption}
\usepackage[table,dvipsnames]{xcolor}
\usepackage{tikz-cd}
\usetikzlibrary{shapes.geometric,calc,angles}
\usetikzlibrary{decorations.markings, arrows.meta}
\tikzset{
mid arrow/.style={postaction={decorate, decoration={
markings,
mark=at position .5 with {\arrow{Straight Barb}}
}}},
}
\tikzset{
dot/.style = {circle, fill, minimum size=#1,
              inner sep=0pt, outer sep=0pt},
dot/.default = 2pt 
}
\usepackage{asymptote}

\usepackage{longtable}
\usepackage[utf8]{inputenc}
\usepackage[OT2,T1]{fontenc}
\usepackage[normalem]{ulem}
\usepackage{hyperref}
\usepackage[customcolors]{hf-tikz}
\usepackage{enumitem}
\newlist{primenumerate}{enumerate}{1}
\setlist[primenumerate,1]{label={\arabic*$'$}}
\hypersetup{
 colorlinks=true,
 linkcolor=DarkOrchid,
 filecolor=blue,
 citecolor=olive,
 urlcolor=orange,
 pdftitle={KM Sha project},
 }
\usepackage{booktabs}

\DeclareSymbolFont{cyrletters}{OT2}{wncyr}{m}{n}
\DeclareMathSymbol{\Sha}{\mathalpha}{cyrletters}{"58}
\DeclareMathSymbol{\Zha}{\mathalpha}{cyrletters}{"11}

\newtheorem{theorem}{Theorem}[section]
\newtheorem{lemma}[theorem]{Lemma}

\newtheorem{proposition}[theorem]{Proposition}
\newtheorem{corollary}[theorem]{Corollary}
\newtheorem{definition}[theorem]{Definition}

\newtheorem*{theorem*}{Theorem}
\numberwithin{equation}{section}
\newtheorem{lthm}{Theorem}

\theoremstyle{remark}
\newtheorem{remark}[theorem]{Remark}

\newcommand{\Iw}{\operatorname{Iw}}
\newcommand{\EC}{\mathsf{E}}

\newcommand{\length}{\operatorname{length}}
\newcommand{\Gr}{\operatorname{Gr}}
\newcommand{\Image}{\operatorname{Im}}

\newcommand{\Gal}{\operatorname{Gal}}
\newcommand{\val}{\operatorname{val}}

\newcommand{\ord}{\operatorname{ord}}

\newcommand{\proj}{\operatorname{proj}}
\newcommand{\rk}{\operatorname{rank}}
\newcommand{\cork}{\operatorname{corank}}
\newcommand{\coker}{\operatorname{coker}}
\newcommand{\Sel}{\operatorname{Sel}}
\renewcommand{\Col}{\operatorname{Col}}

\newcommand{\p}{\mathfrak{p}}

\newcommand{\cY}{\mathcal{Y}}
\newcommand{\cZ}{\mathcal{Z}}
\newcommand{\cO}{\mathcal{O}}

\newcommand{\Q}{\mathbb{Q}}
\newcommand{\Z}{\mathbb{Z}}

\newcommand{\K}{\mathcal{K}}
\newcommand{\cX}{\mathcal{X}^{\bullet}}
\newcommand{\Tr}{\textup{Tr}}

\newcommand{\cyc}{\operatorname{cyc}}
\newcommand{\loc}{\operatorname{loc}}

\makeatletter
\theoremstyle{plain} 
\newtheorem*{intr@thm}{\intr@thmname}

\newtheorem*{c@njecture}{\conjn@name}
\newcommand{\myl@bel}[2]{
 \protected@write \@auxout {}{\string \newlabel {#1}{{#2}{\thepage}{#2}{#1}{}} }
 \hypertarget{#1}{}
 } 

\makeatother

\makeatletter
\newcommand{\mylabel}[2]{#2\def\@currentlabel{#2}\label{#1}}
\makeatother

\title[]{Growth of the Tate--Shafarevich Group in Split Prime $\mathbb{Z}_p$-Extensions}

\author[D.~Kundu]{Debanjana Kundu}
\address[DK]{Department of Mathematics and Statistics\\ University of Regina \\ Regina, SK \\ Canada}
\email{debanjana.kundu@uregina.ca}

\author[K.~M\"uller]{Katharina M\"uller}
\address[KM]{Institut für Theoretische Informatik, Mathematik und Operations Research, Universität der Bundeswehr München, Werner-Heisenberg-Weg 39, 85577 Neubiberg, Germany}
\email{katharina.mueller@unibw.de}


\begin{document}

\begin{abstract}
We study the growth of the $p$-primary Tate--Shafarevich groups of an elliptic curve over a non-cyclotomic $\mathbb Z_p$-extension of an imaginary quadratic field in which one prime above $p$ is ramified and the other is unramified. We treat both the ordinary and supersingular reduction cases. In the supersingular setting, we study signed Selmer groups and Coleman maps at the ramified prime with ordinary-style control at the unramified prime, obtaining growth formulas in the cotorsion, mixed, and non-cotorsion settings. Our results express the finite-layer growth in terms of $(\pm,\Gr)$ and $(0,\Gr)$ Iwasawa invariants, together with the Mordell--Weil contribution.
\end{abstract}

\maketitle

\tableofcontents

\section{Introduction}

The study of the growth of Tate--Shafarevich groups in $\Z_p$-extensions goes back to the classical cyclotomic theory at ordinary primes, where control theorems for the usual Selmer group lead to asymptotic formulas in terms of Iwasawa invariants; see \cite[Corollary~4.11]{Gre_PCMS}.
At supersingular primes the usual control theorem breaks down, and S.-I.~Kobayashi \cite{kobayashi03} introduced the plus/minus Selmer groups and used them to recover analogous growth formulas over the cyclotomic $\Z_p$-extension; see Theorem~1.4 in \textit{op.~cit}.
More recently, A.~Lei--M.~F.~Lim--K.~M{\"u}ller \cite{lei-lim-m} studied the supersingular anti-cyclotomic setting when $p$ splits in the imaginary quadratic field, obtaining asymptotic formulas for the $p$-primary Tate--Shafarevich groups under a generalized Heegner hypothesis.
Subsequently, E.~Isik--A.~Lei \cite{isik-lei} treated the complementary situation in which $p$ is inert in the imaginary quadratic field, proving boundedness of Mordell--Weil ranks and deriving an asymptotic growth formula under cotorsion hypotheses for the signed Selmer groups.
Our paper studies a different, non-cyclotomic $\Z_p$-extension in the split supersingular setting, where one prime above $p$ is ramified while the other remains unramified.

\subsection{Main Results and Proof Ideas}
The following main result is in the case when $p$ is a prime of ordinary reduction.
The result is standard but we include it for the sake of completeness.
In view of Mazur's Growth Number Conjecture (see Section~\ref{sec: ord}) we expect that when $p$ is good ordinary, the Selmer group over the $\Z_p$-extension is $\Lambda$-cotorsion.
The theorem follows from the ordinary control theorem together with the usual Iwasawa growth formula for the Selmer group.

\begin{lthm}[Theorem~\ref{ord-cotor}]
\label{thm A}
Let $\EC/\Q$ be an elliptic curve with good ordinary reduction at $p$.
Let $K$ be an imaginary quadratic field where $p$ splits as $\p \bar{\p}$.
Let $K_\infty$ be the $\Z_p$-extension where $\p$ is totally ramified and $\bar{\p}$ is unramified.
Suppose that $\Sel(\EC/K_\infty)$ is $\Lambda$-cotorsion.
Let $\lambda,\mu$ be the Iwasawa invariants associated with the Selmer group and $r=\rk(\EC(K_\infty))<\infty$.
Then
\[
\val_p \left(\abs{\Sha(\EC/K_n)[p^\infty]}\right) = (\lambda-r)n +\mu p^n+\nu \text{ when } n\gg0. 
\] 
\end{lthm}

The next result considers the case when $p$ is a prime of supersingular reduction.

\begin{lthm}[Corollary~\ref{sha growth cotorsion}]
\label{thm B}
Let $\EC/\Q$ be an elliptic curve with good supersingular reduction at $p>2$ such that $a_p=0$.
Let $K$ be an imaginary quadratic field where $p$ splits as $\p \bar{\p}$.
Let $K_\infty$ be the $\Z_p$-extension where $\p$ is totally ramified and $\bar{\p}$ is unramified.
Suppose that $\Sha(\EC/K_n)[p^\infty]$ is finite for all $n$.
Suppose that both $\Sel^\vee_{\pm, \Gr}(\EC/K_\infty)$ are $\Lambda$-torsion with associated Iwasawa invariants $\lambda_{\pm},\mu_{\pm}$. 
Set $r = \rk \EC(K_\infty)<\infty$.
Define 
\[
\widetilde{\lambda} = \frac{(\lambda_+ + \lambda_-)  -1}{2} \quad \text{ and } \quad \widetilde{\mu} = \begin{cases}
    \left(\frac{p}{p^2-1} + \frac{p\mu_+ + \mu_-}{p+1} \right) & \text{ if $n$ is even,} \\
    \left(\frac{p}{p^2-1} + \frac{\mu_+ + p\mu_-}{p+1} \right) & \text{ if $n$ is odd.} 
\end{cases}
\]
Then 
\[
\val_p \left(\abs{\Sha(\EC/K_n)[p^\infty]}\right) = (\widetilde{\lambda}-r) n  + \widetilde{\mu} p^n + \nu \text{ for } n\gg0.
\]
\end{lthm}

We show in Section~\ref{both positive rank} that both $\Sel^\vee_{\pm, \Gr}(\EC/K_\infty)$ cannot have positive $\Lambda$-rank; see Theorem~\ref{rank bounds}.
There is an analogue of Mazur's Conjecture that has been formulated in the supersingular case, as well; see \cite{leisprung}.
However, the evidence towards it is even more limited than in the ordinary setting.
For the sake of completeness, we study all the different scenarios that may arise (theoretically).
The following theorem summarizes Corollary~\ref{bullet nabla} and Theorem~\ref{main thm sec 7.1}. 

\begin{lthm}
\label{thm C}
Let $\EC/\Q$ be an elliptic curve with good supersingular reduction at $p>2$ such that $a_p=0$.
Let $K$ be an imaginary quadratic field where $p$ splits as $\p \bar{\p}$.
Let $K_\infty$ be the $\Z_p$-extension where $\p$ is totally ramified and $\bar{\p}$ is unramified.
Suppose that $\Sha(\EC/K_n)[p^\infty]$ is finite for all $n$.
Fix $\bullet\in \{\pm\}$.
    Suppose that $\Sel^\vee_{\bullet, \Gr}(\EC/K_\infty)$ is $\Lambda$-torsion and $\Sel^\vee_{-\bullet, \Gr}(\EC/K_\infty)$ has positive $\Lambda$-rank.
    Assume further\footnote{The extra hypotheses are only required for the case $(-1)^n = -\bullet$.} that $\Sel_0(\EC/K)=0$ and $\EC(K_v)[p]=0$ for all $v\in S$ where $S$ is a set of primes containing all primes above $p$, all archimedean primes, all primes where $\EC$ has bad reduction, and all primes ramified in $K/\Q$.
    Then for all $n\gg 0$,
    \[
    \nabla \Sha(\EC/K_n)[p^\infty]^\vee = \begin{cases}
        (\lambda_{\bullet} - r_{\bullet}) + \mu_{\bullet}\phi(p^n) & \text{ if } (-1)^n = \bullet\\
        \lambda' n + \mu'\phi(p^n)& \text{ if } (-1)^{n} = -\bullet.
    \end{cases} 
    \]
    Here $\lambda_{\bullet}$, $\mu_{\bullet}$ denote the Iwasawa invariants associated with $\Sel_{\bullet, \Gr}(\EC/K_\infty)$, and $r_{\bullet}$ is the eventual constant part of the Mordell--Weil rank after subtracting the forced growth coming from the opposite signed cyclotomic factors.
    The invariants $\lambda'$, $\mu'$ are refined invariants associated with $\Sel_{\bullet, \Gr}(\EC/K_\infty)$.
\end{lthm}

For Theorems~\ref{thm B} and \ref{thm C}, the lack of a supersingular control theorem is overcome using signed Selmer groups and Coleman maps.
A new feature is that the two primes above $p$ behave differently: the ramified prime requires signed local conditions, while the unramified prime admits ordinary-style control.
We crucially use the asymmetric local behaviour at the two primes above $p$; in particular, we use signed Coleman-map techniques at the ramified prime and combine this with the exact control at the unramified prime.
This makes it possible to treat not only the cotorsion case but also the mixed non-cotorsion case, where the Mordell--Weil contribution must be separated from the Selmer-theoretic growth.

\subsection*{Acknowledgements}
DK acknowledges the support of NSERC Discovery Grants RGPIN-2026-07384 and DGECR-2026-00254.
This work was partially conducted during KM's visit to DK at the University of Regina in June 2026.
KM's travel was supported in part by a PIMS--Simons Travel Award.

\section{Preliminaries}
\label{sec: prelim}

\subsection{Iwasawa Theory}
\label{sec:Iwasawa Theory}
Fix an odd prime $p$.
Let $K$ be an imaginary quadratic field.
Then there exists a unique $\Z^2_p$-extension $\widetilde{K}$ of $K$.
Hence, there are infinitely many $\Z_p$-extensions of $K$.
Typical examples of $\Z_p$-extensions of $K$ include:
\begin{itemize}
    \item[$\star$] The cyclotomic $\Z_p$-extension $K_{\cyc}$.
    \item[$\star$] The anti-cyclotomic $\Z_p$-extension $K_{\operatorname{ac}}$.
    \item[$\star$] When $p$ splits in $K$ as $p = \p\bar{\p}$, there are the $\p$ (resp. $\bar{\p}$) ramified $\Z_p$-extensions $K_\infty$ (resp. $K'_\infty$).
\end{itemize}
In this article, the main focus will be the study of the extension $K_\infty/K$ where $\p$ is totally ramified and $\bar{\p}$ is inert/unramified.
Note that $K_\infty/\Q$ is not a Galois extension.
We set $\Gamma = \Gal(K_\infty/K) \simeq \Z_p$.
As is usual, we write $K_n$ to denote the $n$-th layer of $K_\infty$ such that $\Gal(K_n/K) \simeq \Z/p^n\Z$.
Finally, we set $\Gamma_n = \Gal(K_\infty/K_n)$.

The \emph{Iwasawa algebra} $\Lambda=\Lambda(\Gamma)$ is the completed group algebra $\Z_p\llbracket \Gamma \rrbracket :=\varprojlim_n \Z_p[\Gamma/\Gamma^{p^n}]$.
Fix a topological generator $\gamma$ of $\Gamma$; this gives an isomorphism of rings 
\begin{align*}
\Lambda &\xrightarrow{\sim} \Z_p\llbracket T\rrbracket \\
\gamma & \mapsto 1+T.
\end{align*}

Let $M$ be a finitely generated torsion $\Lambda$-module.
The \emph{Structure Theorem of $\Lambda$-modules} asserts \cite[Theorem~13.12]{Was97} that $M$ is pseudo-isomorphic to a finite direct sum of cyclic $\Lambda$-modules.
In other words, there is a homomorphism of $\Lambda$-modules
\[
M \longrightarrow \left(\bigoplus_{i=1}^s \Lambda/(p^{m_i})\right)\oplus \left(\bigoplus_{j=1}^t \Lambda/(f_j(T)) \right)
\]
with finite kernel and cokernel.
Here, $m_i>0$ and $f_j(x)$ is a distinguished polynomial (i.e., a monic polynomial with non-leading coefficients divisible by $p$).
The characteristic ideal of $M$ is (up to a unit) generated by the characteristic element,
\[
f_{M}^{(p)}(T) := p^{\sum_{i} m_i} \prod_j f_j(T).
\]
The $\mu$-invariant of $M$ is defined as the power of $p$ in $f_{M}^{(p)}(T)$.
More explicitly,
\[
\mu(M) = \mu_p(M):=\begin{cases}0 & \textrm{ if } s=0\\
\sum_{i=1}^s m_i & \textrm{ if } s>0.
\end{cases}
\]
The $\lambda$-invariant of $M$ is the degree of the characteristic element, i.e.
\[
\lambda(M) = \lambda_p(M) := \sum_{j=1}^t \deg f_j(T).
\]

\subsection{Selmer Groups}
\label{sec:Selmer-definitions}
Let $K$ be an imaginary quadratic field and $p$ be a fixed prime that splits in $K$ as $\p \bar{\p}$.
Let $\EC/\Q$ be an elliptic curve with good reduction at $p$ and base changed to $K$.
We define Selmer groups by prescribing the local conditions at the primes above $p$.
Let $S$ be a set of primes containing all primes above $p$, all infinite primes, all primes where $\EC$ has bad reduction, and all primes ramified in $K/\Q$.

Write $K_\infty$ to denote the $\Z_p$-extension of $K$ where exactly one prime $\p$ is ramified and $\bar{\p}$ remains inert.
\textit{For simplicity, we assume that $\p$ is totally ramified in $K_\infty$ and there is a unique $\bar{\p}$ in $K_\infty/K$, as well.}

Let $L$ be a number field such that $K \subset L \subset K_\infty$.
For $v \in S_p$ and $\mathcal L_v \in \{ \emptyset, \pm, \Gr, 0 \}$, define
\[
\mathcal{J}_{v}(\EC/L) := \begin{cases}
0 & \text{if}\ \mathcal L_v = \emptyset, \\
\bigoplus_{w\mid v} H^1\left( L_w, \EC[p^\infty]\right)/\left(\EC^{\pm}(L_w) \otimes \Q_p/\Z_p\right) & \text{if}\ \mathcal L_v = \pm \text{ and } p \text{ is supersingular}, \\
J_v(\EC/L):= \bigoplus_{w\mid v} H^1\left( L_w, \EC\right)[p^\infty] & \text{if}\ \mathcal L_v = \Gr, \\
{\bigoplus_{w\mid v}}H^1\left( L_w, \EC[p^\infty]\right) & \text{if}\ \mathcal L_v = 0.
\end{cases}
\]
When $\mathcal{L}_v=\emptyset$, there is no condition at $v$; it is called the \textit{empty condition}.
The condition $\mathcal{L}_v={\Gr}$ is the \textit{Greenberg condition} (or the usual Selmer condition) and the condition $\mathcal{L}_v=0$ is the strict condition.
When $p$ is a prime of supersingular reduction, we have the $\pm$ condition first introduced by Kobayashi (when $K=\Q$) and then extended to number fields, see for example \cite{kim09, kim13}.
For any pair $\mathcal{L}=\{ \mathcal{L}_{\p}, \mathcal{L}_{\bar{\p}} \}$, we define the associated $p$-primary Selmer group.
For $v\mid \p$ (resp. $v\mid \bar{\p}$), let $\mathcal{L}_v=\mathcal{L}_\p$ (resp. $\mathcal{L}_v=\mathcal{L}_{\bar{\p}}$).
When $v\in S\setminus S_p$, then 
\[
J_v(\EC/L) = \bigoplus_{w\mid v} H^1\left( L_w, \EC\right)[p^\infty] \simeq \bigoplus_{w\mid v} H^1\left( L_w, \EC[p^\infty]\right) 
\]
where the isomorphism follows from the fact that the image of the local Kummer map is trivial in this case.
Define the $p$-primary $\mathcal{L}$\textit{-Selmer group over} $L$ as follows
\[
\Sel_{{\mathcal{L}}}(\EC/L):=\ker\left\{ H^1\left(K_S/L,\EC[p^{\infty}]\right)\longrightarrow \left(\bigoplus_{v\in S \setminus S_p} J_v(\EC/L)\right)\oplus\left( \bigoplus_{v\in S_p} \mathcal{J}_{v}(\EC/L)\right) \right\} .
\]
Define 
\[
J_{v}(\EC/K_{\infty}):=\varinjlim_{L\subset K_{\infty}} J_{v}(\EC/L),
\]
and the \emph{$p$-primary $\mathcal{L}$-Selmer group over $K_{\infty}$} is defined as follows
\[
\Sel_{{\mathcal{L}}}(\EC/K_\infty):=\ker\left\{ H^1\left(K_S/K_\infty,\EC[p^{\infty}]\right)\longrightarrow \left(\bigoplus_{v\in S \setminus S_p} J_v(\EC/K_\infty)\right)\oplus \left( \bigoplus_{v\in S_p} \mathcal{J}_{v}(\EC/K_\infty)\right)\right\}.
\]

Some possible choices for $\mathcal{L}$ lead to familiar objects of study:
\begin{enumerate}[label=(\alph*)]
\item When $\mathcal{L}=\{\Gr,\Gr\}$, this definition recovers the usual $p$-primary Selmer group, and in this case, we omit $\mathcal{L}$ from the notation.
In our setting, we make the following observation.
At the prime $\bar{\p}$, the module $\EC(K_{n, \bar{\p}})$ is cohomologically trivial; whereas, at the prime $\p$
\[
H^1(K_{\infty, \p}, \EC[p^\infty]) = \EC(K_{\infty, \p}) \otimes \Q_p/\Z_p.
\]
The Selmer groups corresponding to local conditions $(\Gr, \Gr)$ and $(\emptyset, \Gr)$, are equal over $K_\infty$.
\item When $\mathcal{L}=\{0,0\}$, this definition recovers the \textit{fine} Selmer group.
We denote this by $\Sel_0(\EC/K_\infty)$.
\item The Selmer group obtained from $\mathcal{L}=\{\emptyset,0\}$ is, by the Iwasawa Main Conjecture, an algebraic analogue of the $p$-adic $L$-function constructed by M.~Bertolini--H.~Darmon-K.~Prasanna along the anticyclotomic $\Z_p$-extension.
\item When $p$ is a prime of supersingular reduction, the Selmer group obtained from $\mathcal{L}=\{\Gr, \Gr\}$ in fact coincides with the Selmer group with local conditions $\mathcal{L}=\{\emptyset, \Gr\}$. 
\end{enumerate}

\begin{remark}
In \cite[Conjecture~Y]{lim2024structure}, it is conjectured that if $\EC/\Q$ is any elliptic curve and $K$ is a number field, then the dual fine Selmer group over any $\Z_p$-extension $K_\infty/K$ is torsion as a $\Lambda$-module.
Equivalently, $H^2(G_S(K_\infty), \EC[p^\infty])=0$.
We remind the reader that if $K$ is a $p$-rational number field then $G_S(K)$ has $p$-cohomological dimension at most 1.
Since $G_S(K_\infty)$ is a closed subgroup of $G_S(K)$, it follows that $G_S(K_\infty)$ must have $p$-cohomological dimension at most 1, as well.
Thus, the dual fine Selmer group is $\Lambda$-torsion.
\end{remark}

A key tool in many Iwasawa theory proofs is the Control Theorem.
The usual Selmer group $\Sel(\EC/K_n)$ is not $\Lambda$-cotorsion when $p$ is a prime of supersingular reduction (see Lemma~\ref{lem:rank}) and it does not afford a control theorem \cite[p.~51]{Gre_PCMS}.
To avoid this obstacle, we work with $\Sel_{\pm, \Gr}(\EC/K_\infty)$.

Let $T_{\EC}$ denote the Tate module associated with the elliptic curve.
By the Poitou--Tate exact sequence
\begin{equation}
\label{eq: Poitou-Tate plus minus}
H^1(G_S(K_n), T_{\EC}) \longrightarrow \frac{H^1(K_{n, \p}, T_{\EC})}{H^1_{\pm}(K_{n, \p}, T_{\EC})} \times \frac{H^1(K_{n, \bar{\p}}, T_{\EC})}{\EC(K_{n, \bar{\p}}) \otimes \Z_p} \longrightarrow \Sel^\vee_{\pm, \Gr}(\EC/K_n) \longrightarrow \Sel^\vee_0(\EC/K_n) \longrightarrow 0.
\end{equation}
Here $H^1_{\pm}(K_{n, \p}, T_{\EC})$ is the Tate dual of $\EC(K_n, \p) \otimes \Q_p/\Z_p$; i.e., $H^1_{\pm}(K_{n, \p}, T_{\EC})$ is the exact annihilator of $\EC(K_{n, \p}) \otimes \Q_p/\Z_p$ with respect to the local Tate pairing $H^1(K_{n, \p}, \EC[p^\infty]) \times H^1(K_{n, \p}, T_{\EC}) \to \Q_p/\Z_p$. 
An application of the Poitou--Tate exact sequence also yields the following sequence involving the usual (dual) Selmer groups 
\begin{equation}
\label{eq: 2.1}
H^1(G_S(K_n), T_{\EC}) \xrightarrow{\varphi_n} \frac{H^1(K_{n, \p}, T_{\EC})}{\EC(K_{n, \p}) \otimes \Z_p} \times \frac{H^1(K_{n, \bar{\p}}, T_{\EC})}{\EC(K_{n, \bar{\p}}) \otimes \Z_p} \longrightarrow \Sel^\vee(\EC/K_n) \longrightarrow \Sel^\vee_0(\EC/K_n) \longrightarrow 0.
\end{equation}

\section{Ordinary Case}
\label{sec: ord}
{Suppose $\EC/\Q$ is an elliptic curve, $K$ is an imaginary quadratic field, and $p$ is a prime of good ordinary reduction for $\EC$.
Let $\mathcal{K}/K$ be a $\Z_p$-extension, and write $\mathcal{K}_n$ to denote the unique subfield of degree $p^n$ of $K$ in $\mathcal{K}$.
Further suppose that every prime of bad reduction of $\EC$ is finitely decomposed in $K_\infty/K$.
Then B.~Mazur \cite{Maz84} predicts that for $n \gg 0$ the usual Selmer group has the following growth behaviour
\[
\operatorname{corank}_{\Z_p}\Sel(\EC/\mathcal{K}_n) = cp^n + O(1),
\]
where 
\[
c = \begin{cases}
    0 & \textrm{ if } \mathcal{K} \neq K_{\operatorname{ac}} \text{ or } (\EC,K) \textrm{ has `sign' } +1\\
    1 & \textrm{ if } \mathcal{K} = K_{\operatorname{ac}}, (\EC,K) \textrm{ has `sign' } -1 \textrm{ and is `generic'}\\
    2 & \textrm{ if } \mathcal{K} = K_{\operatorname{ac}}, (\EC,K) \textrm{ has `sign' } -1 \textrm{ and is `exceptional'}.
\end{cases}
\]
Here, we write $K_{\operatorname{ac}}$ to mean the anti-cyclotomic $\Z_p$-extension of $K$. We refer the reader to \textit{loc.~cit.} for the precise meanings of the words sign, generic, and exceptional.
In view of this conjecture, we expect that when $p$ splits in $K$ and we are working with the $\Z_p$-extension where $\p$ is totally ramified and $\bar{\p}$ is unramified, the Selmer group $\Sel(\EC/K_\infty)$ is always $\Lambda$-cotorsion.
There is some modest work in this direction, see for example \cite{Gre_PCMS, GHKL, KL25, KMS, KL25_general}.
However, the desired cotorsionness property of the Selmer group in our case of interest is not known in full generality. }

The following result is standard but we include it for the sake of completeness.

\begin{theorem}
\label{ord-cotor}
Let $\EC/\Q$ be an elliptic curve with good ordinary reduction at $p$.
Let $K$ be an imaginary quadratic field where $p$ splits as $\p \bar{\p}$.
Let $K_\infty$ be the $\Z_p$-extension where $\p$ is totally ramified and $\bar{\p}$ is unramified.
Suppose that $\Sel(\EC/K_\infty)$ is $\Lambda$-cotorsion.
Let $\lambda,\mu$ be the Iwasawa invariants associated with the Selmer group and $r=\rk(\EC(K_\infty))<\infty$.
Then
\[
\val_p \left(\abs{\Sha(\EC/K_n)[p^\infty]}\right) = (\lambda-r)n +\mu p^n+\nu \text{ when } n\gg0. 
\] 
\end{theorem}

\begin{proof}
As $\Sel(\EC/K_\infty)$ is cotorsion, it follows that $\EC(K_\infty)$ is of finite rank.
The growth formula for the Tate--Shafarevich group follows from a standard control theorem; see for example \cite[Theorem~4.1]{Gre_PCMS}. 
\end{proof}

\section{Coleman maps}

Henceforth, we consider the case that $p\geq 3$ is a prime of supersingular reduction with $a_p=0$.

\subsection{Ramified \texorpdfstring{$\Z_p$}{}-extensions}
Let $\EC/\Q_p$ be a supersingular elliptic curve with $a_p=0$.
Let $\K_\infty/\Q_p$ be a \textit{ramified} $\Z_p$-extension with intermediate fields $\K_n$.
Set $\Gamma = \Gal(\K_\infty/\Q_p)\simeq \Z_p$ and as is usual, set $\Gamma_n = \Gamma^{p^n} \simeq \Gal(\K_\infty/\K_n)$.
Let $\widehat{\EC}$ be the formal group associated to $\EC$.
Following B.~D.~Kim \cite{kim} we make the following definition.

\begin{definition}
Keep the notation introduced before.
Set $\K_{-1}=\K_0$.
Then
    \begin{align*}\widehat{\EC}^+(\K_n) & =\{P\in \widehat{\EC}(\K_n)\mid \textup{Tr}_{n,m+1}P\in \widehat{\EC}(\K_m), 0\le m\le n-1, 2\mid m\}\\
    \widehat{\EC}^-(\K_n) & =\{P\in \widehat{\EC}(\K_n)\mid \textup{Tr}_{n,m+1}P\in \widehat{\EC}(\K_m), -1\le m\le n-1, 2\nmid m\}.
    \end{align*} 
\end{definition}

In analogy with Kobayashi \cite{kobayashi03}, Kim defines norm-coherent points which we explain below.
First define a formal group law $\mathcal{F}$ that is isomorphic to $\widehat{\EC}$ and then define points $b_n\in \mathcal{F}(\K_n(\mu_p))$ with the property 
\begin{equation}
\label{formal log}
\log_{\mathcal{F}}(b_n)=\sum_{j=1}^\infty (-1)^{j-1}p^j + \pi_n + \frac{\pi_{n-2}}{p} + \frac{\pi_{n-4}}{p^2} + \dots,
\end{equation}
where $\pi_n$ is a uniformizer for $\K_n(\mu_p)$ and $\pi_m=0$ for $m<0$.
Set $e_n=\Tr_{\K_n(\mu_p),\K_n}(b_n)$ and $c_n$ to be the image of $e_n$ in $\widehat{\EC}(\K_n)$.
The plus/minus points are then defined as follows 
\[
c^+_{2n} =c_{2n}, \quad c^+_{2n+1}=c^+_{2n}, \quad c^-_{2n+1} =-c_{2n+1}, \quad c^-_{2n} =c^-_{2n-1}.
\]
These points have the following trace relations
\begin{align*}
    \Tr_{2n,2n-1}(c^+_{2n})&=c^+_{2n-1}\quad \forall n\ge 1, \\
    \Tr_{2n+1,2n}(c^-_{2n+1})&=c^-_{2n}\quad \quad \forall n\ge 0.
\end{align*}

Recall that the Iwasawa algebra $\Lambda = \Z_p\llbracket \Gamma\rrbracket$ is identified with $\Z_p\llbracket T \llbracket$ where a fixed topological generator $\gamma\mapsto T+1$.
For each $n\geq 0$, define
\[
\omega_n(T) = (T+1)^{p^n}-1.
\]
Then, we can identify $\Lambda_n = \Z_p[G_n]$ with $\Z_p[T]/\langle \omega_n(T) \rangle$.

Define $C_n^\pm$ as the $\Lambda^{\pm}_n$ submodule of $\widehat{\EC}^\pm(\K_n)$ generated by $c_n^\pm$.
By \cite[Proposition~3.11]{kim}, we know that $C_n^\pm$ has finite index in  $\widehat{\EC}^\pm(\K_n)$ if we can show $\widehat{\EC}(\Q_p)=C_0^\pm$.
For the minus sign this is immediate from the construction (as pointed out by Kim).
It remains to check it for the plus sign.
For this, it suffices to show that $\log_{\widehat{\EC}}(c^+_0)$ generates the maximal ideal of $\Q_p$.
As $\widehat{\EC}$ is isomorphic to $\mathcal{F}$ and as $\Q_p(\mu_p)/\Q_p$ is totally ramified, it suffices to show that $\log_F(b_1)$ generates the maximal ideal of $\Q_p(\mu_p)$.
But, this is immediate from equation \eqref{formal log}. 

For every $n$, we define the following polynomials
\[
\omega_0^{\pm}(T)=T,\quad \omega_n^+(T)= T \prod_{\substack{2\le m\le n\\ m\textup{ even}}}\Phi_m(T+1),\quad \omega_n^-(T)= 
T\prod_{\substack{1\le m\le n\\ m\textup{ odd}}}\Phi_m(T+1).
\]
As before, we define $\Lambda_n^\pm=\Lambda/\langle \omega_n^\pm(T)\rangle$ and $\Lambda^\pm=\varprojlim_n \Lambda_n^\pm$.
In our setting we have the following result.

\begin{proposition}
\label{kim prop}
With notation introduced before, the following assertions hold
\begin{align*}
(\widehat{\EC}^\pm(\K_n)\otimes\Q_p/\Z_p)^\vee &\cong \Lambda_n^\pm\\ (\varinjlim_n\widehat{\EC}^\pm(\K_n)\otimes \Q_p/\Z_p)^\vee & \cong \Lambda^\pm.
\end{align*}
\end{proposition}

\begin{proof}
See \cite[Proposition~3.10]{kim}.    
\end{proof}

We furthermore get a decomposition of $\widehat{\EC}(\K_n)$.

\begin{lemma}
\label{decomposition}
For all $n\ge 0$ we have a short exact sequence
\[
0\to \widehat{\EC}(\Q_p)\to \widehat{\EC}^+(\K_n)\oplus \widehat{\EC}^-(\K_n)\to \widehat{\EC}(\K_n)\to 0,
\]
where $\widehat{\EC}(\Q_p)\to \widehat{\EC}^+(\K_n)\oplus \widehat{\EC}^-(\K_n)$ is given by diagonal embedding and $\widehat{\EC}^+(\K_n)\oplus \widehat{\EC}^-(\K_n)\to \widehat{\EC}(\K_n)$ is given by $(a,b)\mapsto a-b$.
\end{lemma}

\begin{proof}
The proof closely follows \cite[Proposition 8.12(ii)]{kobayashi03}.
We do this in two steps: we first show that $\widehat{\EC}(\Q_p)=\widehat{\EC}^+(\K_n)\cap \widehat{\EC}^-(\K_n)$ and further show that $\widehat{\EC}(\K_n)=\widehat{\EC}^+(\K_n)+\widehat{\EC}^-(\K_n)$.

For the first step, suppose that $P\in \widehat{\EC}^+(\K_n)\cap \widehat{\EC}^-(\K_n)$.
The defining trace conditions for the $+$ and $-$ groups together impose the trace condition at every intermediate layer.
One can prove as in \cite[Proposition~8.7]{kobayashi03} that $\widehat{\EC}(\K_n(\mu_p))$ does not contain any $p$-power torsion points.
Therefore, we can argue inductively down the tower as in \textit{op.~cit.} because if a power of $p$ annihilates $P^\sigma-P$, then $P^\sigma = P$, so $P$ descends to the preceding layer; here $\Gal(\K_{n}/\K_{n-1}) = \langle \sigma \rangle$.
The reverse inclusion follows from the definition.
As a consequence, the above sequence is left exact.

To show right exactness, we once more work with the formal group\footnote{For a finite extension $\mathfrak{L}/\Q_p$, we write $\mathcal{F}(\mathfrak{L})$ for $\mathcal{F}(\mathfrak{m}_{\mathfrak{L}})$, where $\mathfrak{m}_{\mathfrak{L}}$ denotes the maximal ideal of the ring of integers of $\mathfrak{L}$.} $\mathcal{F}$.
Let $D_n\subset \mathcal{F}(\K_n(\mu_p))$ be the $\Lambda[\Gal(\Q_p(\mu_p)/\Q_p)]$-submodule generated by $b_n$.
It suffices to show that for all $n$,
\begin{equation}
\label{step in between}
D_n+\mathcal{F}(\K_{n-1}(\mu_p))=\mathcal{F}(\K_n(\mu_p)).
\end{equation}
Indeed, as $\K_n(\mu_p)/\K_n$ is a tamely ramified extension of degree prime to $p$, taking the trace to $\K_n$ implies that $\widehat{\EC}(\K_n)=\Lambda c_n+\widehat{\EC}(\K_{n-1})$; by induction we get $\widehat{\EC}^+(\K_n)+\widehat{\EC}^-(\K_n)=\widehat{\EC}(\K_n)$.

We now show \eqref{step in between}.
By definition
\[
\log_{\mathcal{F}}(b_n)\in \pi_n+\K_{n-1}(\mu_p).
\]
Since $\widehat{\EC}(\K_n(\mu_p))$ does not contain any torsion points, $\log_\mathcal{F}$ is injective,
and $\log_\mathcal{F}(\K_n(\mu_p))\cap \K_{n-1}=\log_{\mathcal{F}}(\K_{n-1}(\mu_p))$.
We obtain
\[
\log_{\mathcal{F}}(\K_n(\mu_p))/\log_{\mathcal{F}}(K_{n-1}(\mu_p))\cong \pi_n\cO_{\K_n(\mu_p)}/\pi_{n-1}\cO_{\K_{n-1}(\mu_p)}.
\]
The last quotient is generated by $\pi_n$ and by taking its Galois conjugates we obtain the desired equality.
\end{proof}

Let $T_{\EC}$ be the $p$-adic Tate module associated to $\EC$.
Consider the pairing
\[
H^1(\K_n,\EC[p^\infty])\times H^1(\K_n,T_{\EC})\to \Q_p/\Z_p,
\]
and let $H^1_\pm(\K_n,T_{\EC})$ be the exact annihilator of $\widehat{\EC}^\pm(\K_n)\otimes \Q_p/\Z_p$. 
Following Kim \cite{kim}, define the $\pm$-Coleman maps
\[
\Col^\pm_n\colon H^1(\K_n,T_{\EC}) \longrightarrow \Lambda_n^\pm
\]
with the following properties
\begin{itemize}
    \item[$\star$] the maps $\Col_n^\pm$ are compatible with the corestriction $\textup{Cor}_{n,n-1}\colon H^1(\K_n,T_{\EC})\to H^1(\K_{n-1},T_{\EC})$.
    \item[$\star$] the maps $\Col_n^\pm$ are surjective.
    \item[$\star$] $\ker(\Col_n^\pm)=H^1_{\pm}(\K_n,T)$. 
\end{itemize}
We refer the reader to \cite[Propositions 3.7, 3.8, and 3.9]{kim}.
The last two points imply that we obtain isomorphisms
\begin{equation}
\label{from kim 3.7-9}
\Col^\pm_n\colon H^1(\K_n,T_{\EC})/H^1_{\pm}(\K_n,T_{\EC})\cong \Lambda_n^\pm.
\end{equation}

\subsection{Unramified \texorpdfstring{$\Z_p$}{}-extensions}
\label{unramified Zp ext}
Let $\EC$ and $\K$ be defined as in the previous section.
Let $\K_\infty/\mathcal{K}$ be an unramified $\Z_p$-extension with intermediate extensions $\K_n$.
We know from \cite[Theorem 4.1]{nickel-ellerbrock} that $\widehat{\EC}(\K_n)$ is cohomologically trivial.
In particular, $\widehat{\EC}(\K_{n-1})=\Tr_{n,n-1}\widehat{\EC}(\K_n)$ for all $n\ge 2$.
Thus, $\widehat{\EC}(\K_m)$ behaves more like an ordinary prime despite being supersingular.
Indeed, consider the following exact diagram:
\[
\begin{tikzcd}
    0\to \EC(\K_n)\otimes \Q_p/\Z_p\arrow[r]\arrow[d] &H^1(\K_n,\EC[p^\infty])\arrow[r] \arrow[d]&\frac{H^1(\K_n,\EC[p^\infty])}{\EC(\K_n)\otimes \Q_p/\Z_p}\arrow[d]\arrow[r]& 0\\
     0\to (\EC(\K_\infty)\otimes \Q_p/\Z_p)^{\Gamma_n}\arrow[r] &H^1(\K_\infty,\EC[p^\infty])^{\Gamma_n}\arrow[r] &\left(\frac{H^1(\K_\infty,\EC[p^\infty])}{\EC(\K_\infty)\otimes \Q_p/\Z_p}\right)^{\Gamma_n}\arrow[r]&H^1(\Gamma_n,\EC(\K_\infty)\otimes\Q_p/\Z_p)
\end{tikzcd}
\]

\begin{lemma}
\label{isomorphis-ordinary}
The three vertical maps in the above diagram are isomorphisms. 
\end{lemma}

\begin{proof}
In our supersingular setting, we know that
\[
\EC(\K_m)\otimes \Q_p/\Z_p=\widehat{\EC}
(\K_m)\otimes \Q_p/\Z_p
\]
because $\widetilde{\EC}(\kappa)[p]$ is trivial, where $\kappa$ denotes residue field.
Consider the short exact sequence
\[
0 \to \EC(\K_m)\otimes \Z_p\to \EC(\K_m)\otimes \Q_p \to \EC(\K_m)\otimes \Q_p/\Z_p \to 0.  
\]
The cohomological triviality of $\widehat{\EC}(\K_n)$ implies that for $m\ge n$ we have an exact sequence
\[
0=H^1(\Gamma_n,\EC(\K_m)\otimes \Q_p)\to H^1(\Gamma_n,\EC(\K_m)\otimes \Q_p/\Z_p)\to H^2(\Gamma_n,\EC(\K_m)\otimes\Z_p)=0.
\]
Taking appropriate limits, we obtain $H^1(\Gamma_n,\EC(\K_\infty)\otimes\Q_p/\Z_p)=0$ and the above diagram becomes
    \[
\begin{tikzcd}
    0\to \EC(\K_n)\otimes \Q_p/\Z_p\arrow[r]\arrow[d] &H^1(\K_n,\EC[p^\infty])\arrow[r] \arrow[d]&\frac{H^1(\K_n,\EC[p^\infty])}{\EC(\K_n)\otimes \Q_p/\Z_p}\arrow[d]\arrow[r]& 0\\
     0\to (\EC(\K_\infty)\otimes \Q_p/\Z_p)^{\Gamma_n}\arrow[r] &H^1(\K_\infty,\EC[p^\infty])^{\Gamma_n}\arrow[r] &\left(\frac{H^1(\K_\infty,\EC[p^\infty])}{\EC(\K_\infty)\otimes \Q_p/\Z_p}\right)^{\Gamma_n}\arrow[r]&0
\end{tikzcd}
\]
Furthermore, we have an exact sequence
\[
0\to \EC(\K_n)\otimes \Z_p\to \EC(\K_n)\otimes \Q_p\to (\EC(\K_m)\otimes \Q_p/\Z_p)^{\Gamma_n}\to H^1(\Gamma_n, \EC(\K_m)\otimes \Z_p)=0,
\]
where once again we have used cohomological triviality of $\widehat{\EC}(\K_m)$ to obtain the triviality of the first cohomology group on the right.
This yields the desired isomorphism of the left vertical map.

The middle vertical map is an isomorphism by the inflation-restriction exact sequence using the fact that $\EC(\K_n)[p]=0$ (since $\EC/\Q_p$ is supersingular).
By the snake lemma, the right vertical map is an isomorphism. 
\end{proof}

\begin{proposition}
\label{pro:control}
With notation and assumptions as before  
\begin{align*}
\left(\frac{H^1(\K_\infty,\EC[p^\infty])}{\EC(\K_\infty)\otimes \Q_p/\Z_p}\right)^\vee  \cong \Lambda \quad \text{ and } \quad
\left(\frac{H^1(\K_n,\EC[p^\infty])}{\EC(\K_n)\otimes \Q_p/\Z_p}\right)^\vee \cong \Lambda_n.
\end{align*}
\end{proposition}

\begin{proof}
Let $M_n=\dfrac{H^1(\K_n,\EC[p^\infty])}{\EC({\K}_n)\otimes \Q_p/\Z_p}$ and set $M = M_\infty$.
By Lemma~\ref{isomorphis-ordinary} we know that $M_n \simeq M^{\Gamma_n}$.
Equivalently,
\[
M_n^\vee \simeq (M^\vee)_{\Gamma_n} \simeq M^\vee/(\omega_n).
\]
We know that $H^1(\K_\infty,\EC[p^\infty])$ is $\Lambda$-cofree of rank $2$; see \cite[Corollary~2]{greenberg}.
In particular, we know that
\[
\cork_{\Z_p}H^1(\K_n,\EC[p^\infty]) = 2p^n.
\]
On the other hand, $\EC(\K_n)\otimes \Q_p/\Z_p$ is divisible of $\Z_p$-corank $p^n$.
Consequently, we observe that $M_n$ is divisible and has $\Z_p$-corank $p^n$.
Therefore, $M^\vee_{\Gamma_n}$ is $\Z_p$-free of rank $p^n$.
Further observe that we have an injection $M^\vee \hookrightarrow H^1(\K_\infty,\EC[p^\infty])^\vee \simeq \Lambda^2$.
This means $M^\vee$ is torsion-free.
By Nakayama's lemma, we conclude that $M^\vee$ is cyclic.
But a cyclic quotient $M^\vee \simeq \Lambda/I$ is torsion-free if and only if $I=0$; thus $M^\vee$ is free of $\Lambda$-rank $1$.
The second claim is now immediate.
\end{proof}

\begin{remark}
The exact annihilator of $\EC(K_n)\otimes \Q_p/\Z_p$ in $H^1(\K_n,T_{\EC})$ is $\EC(\K_n)\otimes \Z_p$  under the pairing
\[
H^1(\K_n, \EC[p^\infty])\times H^1(\K_n,T_{\EC})\longrightarrow \Q_p/\Z_p.
\] 
\end{remark}
The local structure at $\overline{\p}$ allows us to deduce the following.
\begin{lemma}
\label{lem:rank}
Let $\EC/\Q$ be an elliptic curve with supersingular reduction at $p$.
Let $K$ be an imaginary quadratic field where $p$ splits as $\p \bar{\p}$.
Let $K_\infty$ be the $\Z_p$-extension where $\p$ is totally ramified and $\bar{\p}$ is unramified.
$\Sel(\EC/K_\infty) = \Sel_{\emptyset, \Gr}(\EC/K_\infty)$ has $\Lambda$-corank at least 1.
\end{lemma}

\begin{proof}
Let $K_n$ be the $n$-th layer of the $\Z_p$-extension $K_\infty/K$.
At the finite level we have the exact sequence
\[
0 \longrightarrow \Sel(\EC/K_n) \longrightarrow \Sel_{\emptyset, \Gr}(\EC/K_n) \longrightarrow \EC(K_{n, \p}) \otimes \Q_p/\Z_p. 
\]
By definition of the Selmer group, we have
\[
0 \longrightarrow \Sel_{\emptyset, \Gr}(\EC/K_n) \longrightarrow H^1(G_S(K_n), \EC[p^\infty]) \longrightarrow \frac{H^1(K_{n, \bar{\p}}, \EC[p^\infty])}{\EC(K_{n, \bar{\p}}) \otimes \Q_p/\Z_p}.
\]
Note that the global cohomology group has rank at least $2p^n$, whereas the local quotient has rank $p^n$.
Note that it follows from Proposition~\ref{pro:control} that $\Sel_{\emptyset, \Gr}(\EC/K_n)$ affords a control theorem.
It follows that $\Sel(\EC/K_\infty) = \Sel_{\emptyset, \Gr}(\EC/K_\infty)$ has $\Lambda$-corank at least $1$.
\end{proof}

\section{Control theorems}
{Let $\EC/\Q$ be an elliptic curve with good supersingular reduction at $p$.
Let $K$ be an imaginary quadratic field where $p$ splits as $\p \bar{\p}$.
Let $K_\infty$ be the $\Z_p$-extension where $\p$ is totally ramified and $\bar{\p}$ is unramified, and let $K_n$ denote the $n$-th layer of this extension.}
Throughout this section, we use the following notation.
Given a $\Lambda_n$-module $M^\vee_n$, we write $(M^\vee_n)_{\omega^{\pm}_n=0}$ to mean the largest quotient on which $\omega_n^{\pm}$ acts as zero and we write $M_n^{\omega^{\pm}_{n} =0}$ to denote its Pontryagin dual.
This is precisely the subspace on which $\omega_n^{\pm}$ acts as zero.

\begin{theorem}[Control Theorem] 
\label{control}
The following natural map is an isomorphism
\[
\Sel^{\omega_n^\pm=0}_{\pm,\Gr}(\EC/K_n) \longrightarrow \Sel^{\omega_n^\pm=0}_{\pm, \Gr}(\EC/K_\infty).
\]
\end{theorem}
\begin{proof}
Consider the following commutative diagram
\[
\begin{tikzcd}
       0\to \Sel^{\omega_n^\pm=0}_{\pm,\Gr}(\EC/K_n)\arrow[r]\arrow[d]&H^1(G_S(K_n),\EC[p^\infty])^{\omega_n^\pm=0}\arrow[r]\arrow[d]&\left(\frac{H^1(K_{n,\p},\EC[p^\infty])}{\widehat{\EC}^\pm(K_{n,\p})\otimes \Q_p/\Z_p}\right)^{\omega_n^\pm=0}\times \left(\frac{H^1(K_{n,\bar{\p}},\EC[p^\infty])}{\widehat{\EC}(K_{n,\bar{\p}})\otimes \Q_p/\Z_p}\right)^{\omega_n^\pm=0}\arrow[d]\\
        0\to \Sel^{\omega_n^\pm=0}_{\pm,\Gr}(\EC/K_\infty)\arrow[r]&H^1(G_S(K_\infty),\EC[p^\infty])^{\omega_n^\pm=0}\arrow[r]&\left(\frac{H^1(K_{\infty, \p},\EC[p^\infty])}{\widehat{\EC}^\pm(K_{\infty,\p})\otimes \Q_p/\Z_p}\right)^{\omega_n^\pm=0}\times \left(\frac{H^1(K_{\infty,\bar{\p}},\EC[p^\infty])}{\widehat{\EC}(K_{\infty,\bar{\p}})\otimes \Q_p/\Z_p}\right)^{\omega_n^\pm=0}
\end{tikzcd}
\]
Recall that $\EC(K_\infty)[p]=0$ as $p$ is a supersingular prime. 
The inflation-restriction exact sequence gives 
\[
H^1(G_S(K_n),\EC[p^\infty])\cong H^1(G_S(K_\infty),\EC[p^\infty])^{\Gamma_n}\cong H^1(G_S(K_\infty),\EC[p^\infty])^{\omega_n=0}.
\]
The last isomorphism use the fact that the $\Gamma_n$-invariants are precisely the elements annihilated by $\omega_n$.
Taking the submodule on which $\omega_n^\pm$ acts as zero shows that the middle vertical arrow is an isomorphism.
{This forces the kernel of the left vertical map to be trivial, as desired.}

The claim of the lemma follows from the snake lemma once we can show that the kernel of the right vertical map is trivial.
By Lemma~\ref{isomorphis-ordinary} 
\[
\frac{H^1(K_{n,\bar{\p}},\EC[p^\infty])}{\widehat{\EC}(K_{n,\bar{\p}})\otimes \Q_p/\Z_p}\cong \left(\frac{H^1(K_{\infty,\bar{\p}},\EC[p^\infty])}{\widehat{\EC}(K_{\infty,\bar{\p}})\otimes \Q_p/\Z_p}\right)^{\Gamma_n}.
\]
Taking again the subspace on which $\omega_n^\pm$ acts as zero shows that the local control map at $\bar\p$ is an isomorphism.
We are only left to consider the kernel of the local map at $\p$.
The dual of this  map is given by
\[\left(\frac{H^1(K_{\infty,\p},T_{\EC})}{H^1_\pm(K_{\infty,\p},T_{\EC})}\right)^
{\omega_n^\pm=0} \longrightarrow \left(\frac{H^1(K_{n,\p},T_{\EC})}{H^1_\pm(K_{n,\p},T_{\EC})}\right)^{\omega_n^\pm=0},
\]
which are isomorphisms because the Coleman maps are compatible, surjective, and their kernels are $H^1_\pm(K_{n,\p},T_{\EC})$.
\end{proof}

The following result provides equivalent criteria for torsionness of $\Sel^\vee_{\pm, \Gr}(\EC/K_\infty)$.

\begin{theorem}
\label{rank-condition}
Suppose that $\Sha(\EC/K_n)[p^\infty]$ is finite for all $n$.
Then the following are equivalent
\begin{itemize}
    \item[\textup{(}i\textup{)}] Both $\Sel_{\pm,\Gr}(\EC/K_\infty)$ are $\Lambda$-cotorsion modules.
    \item[\textup{(}ii\textup{)}] The Mordell--Weil rank of $\EC(K_n)$ is uniformly bounded as $n\to \infty$.
    \item[\textup{(}iii\textup{)}] $H^2(G_S(K_\infty),\EC[p^\infty])=0$ and the following map is surjective 
    \[
    H^1(G_S(K_\infty),\EC[p^\infty]) \longrightarrow \left(\bigoplus_{v\in S \setminus S_p} J_v(\EC/K_\infty)\right)\oplus\left( \bigoplus_{v\in S_p} \mathcal{J}_{v}(\EC/K_\infty)\right).
    \]
\end{itemize}
\end{theorem}

\begin{proof}
Note that $(\omega_n^{\mp}/T)\Sel(\EC/K_n)\subset \Sel_{\pm,\Gr}(\EC/K_n)[\omega_n^\pm]$.
Because $\gcd(\omega_n^{+}/T, \omega_n^{-}/T)=1$, it follows that the index of $\Sel_{+,\Gr}(\EC/K_n)[\omega_n^+]+\Sel_{-,\Gr}(\EC/K_n)[\omega_n^-]$ in $\Sel(\EC/K_n)$ is finite. 

By Control Theorem~\ref{control} the $(\pm,\Gr)$-Selmer groups are $\Lambda$-cotorsion if and only if the $\Z_p$-corank of $\Sel_{\bullet,\Gr}(\EC/K_n)[\omega_n^\bullet]$ is uniformly bounded for $\bullet\in\{\pm\}$.
Thus
\begin{align*}
\text{Both }\Sel_{\pm,\Gr}(\EC/K_\infty)
\textup{ are $\Lambda$-cotorsion} &\Longleftrightarrow \Sel(\EC/K_n) \textup { has uniformly bounded $\Z_p$-corank.}\\
& \Longleftrightarrow \EC/K_n \textup { has uniformly bounded Mordell--Weil rank.}
\end{align*}
The last equivalence uses the assumption that $\Sha(\EC/K_n)[p^\infty]$ is finite for all $n$.
This proves the equivalence of (i) $\Leftrightarrow$ (ii). 

Consider the Poitou--Tate exact sequence
\begin{multline*}
0\longrightarrow \Sel_{\pm,\Gr}(\EC/K_\infty) \longrightarrow H^1(G_S(K_\infty),\EC[p^\infty]) \longrightarrow \left(\bigoplus_{v\in S \setminus S_p} J_v(\EC/K_\infty)\right)\oplus\left( \bigoplus_{v\in S_p} \mathcal{J}_{v}(\EC/K_\infty)\right) \\ \longrightarrow  \mathfrak{S}_{\pm,\Gr}(\EC/K_\infty)^\vee \longrightarrow H^2(G_S(K_\infty),\EC[p^\infty]) \longrightarrow 0,
\end{multline*}
where $\mathfrak{S}_{\pm,\Gr}(\EC/K_\infty)\subset H^1_{\Iw}(T_{\EC})$ is a compact Selmer group (with respect to the $(\pm,\Gr)$ conditions).
By \cite[Proposition~3]{greenberg} we know
\[
\cork_{\Lambda}(H^1(G_S(K_\infty),\EC[p^\infty]))- \cork_{\Lambda}(H^2(G_S(K_\infty),\EC[p^\infty]))=[K:\Q]=2. \]
By \cite[Propositions~1 and 2]{greenberg} and our local analysis, we calculate
\[
\cork_{\Lambda}\left(\left(\bigoplus_{v\in S \setminus S_p} J_v(\EC/K_\infty)\right)\oplus\left( \bigoplus_{v\in S_p} \mathcal{J}_{v}(\EC/K_\infty)\right)\right)=2.
\]
It is now immediate that 
\[
\text{Both } \Sel_{\pm,\Gr}(\EC/K_\infty) \text{ are $\Lambda$-cotorsion} \Longleftrightarrow \text{Both } \mathfrak{S}_{\pm}(\EC/K_\infty) \text{ are $\Lambda$-torsion}.
\]
{Since the compact Selmer group is a } submodule of $H^1_{\Iw}(T_\EC)$, it is $\Lambda$-torsion free; see \cite[Lemma~2.6]{lei-fine-mordell-weil}.
Therefore, both $\Sel_{\pm,\Gr}(\EC/K_\infty)$ are $\Lambda$-cotorsion precisely when both $\mathfrak{S}_{\pm,\Gr}(\EC/K_\infty)=0$ and
\[
H^1(G_S(K_\infty),\EC[p^\infty])\longrightarrow\left(\bigoplus_{v\in S \setminus S_p} J_v(\EC/K_\infty)\right)\oplus\left( \bigoplus_{v\in S_p} \mathcal{J}_{v}(\EC/K_\infty)\right)
\] being surjective.
This in turn is equivalent to (iii). 
\end{proof}
\begin{remark}
    If only one of the two Selmer groups is $\Lambda$-cotorsion we still get the vanishing of $H^2(G_S(K_\infty),\EC[p^\infty])$. 
\end{remark}

For the rest of the section, we assume that $H^2(G_S(K_\infty),\EC[p^\infty])=0$.

\begin{theorem}
\label{H1 Iw free of rank 2}
Suppose that $H^2(G_S(K_\infty),\EC[p^\infty])=0$, then $H^1_{\Iw}(T_\EC)$ is free of $\Lambda$-rank $2$.
\end{theorem}

\begin{proof}
By \cite[Lemma~2.6]{lei-lim2} $H^1_{\Iw}(T_\EC)$ is a torsion free $\Lambda$-module\footnote{Note that Lei--Lim prove this for the cyclotomic $\Z_p$-extension.
But their proof does not depend on this fact.}.
Using Theorem~\ref{rank-condition}(iii) the claim now follows from \cite[proof of Proposition~2.9]{lei-lim2}.
\end{proof}

In the next result we provide sufficient conditions to show the vanishing of the second cohomology group.

\begin{proposition}
Let $\EC/\Q$ be an elliptic curve of rank at most 1 such that upon base change $\EC/K$ has rank at most $\textup{rank}(\EC/\Q)+1$.
Suppose that $\EC(K_v)[p^\infty]=0$ for all $v\in S$.
Assume further that $\Sha(\EC/K_n)[p^\infty]$ is finite for all $n$.
Then $H^2(G_S(K_\infty),\EC[p^\infty])=0$.
\end{proposition}

\begin{proof}
Let $\EC^K$ be the twist of $\EC$ by $K$.
Note that 
\[
H^1(G_S(K),\EC[p^\infty])=H^1(G_S(\Q),\EC[p^\infty])\oplus H^1(G_S(\Q),\EC^K[p^\infty]).
\]
We have similar decompositions for $\Sel_0(\EC/K)$ and $\Sha(\EC/K)[p^\infty]$.
The assumptions on the rank of $\EC/\Q$ and $\EC/K$ imply that
\[
\ker(\EC(K) \otimes \Q_p/\Z_p \longrightarrow \bigoplus_{v\mid p} \EC(K_v) \otimes \Q_p/\Z_p)
\]
is finite.
This kernel is the \textit{fine Mordell--Weil group} and is denoted by $\mathcal{M}(\EC/K)$.
We know that the fine Selmer group sits inside a short sequence
\[
0 \longrightarrow \mathcal{M}(\EC/K) \longrightarrow \Sel_0(\EC/K) \longrightarrow \Zha(\EC/K)[p^\infty] \longrightarrow 0,
\]
where the rightmost object is called the \textit{fine Tate--Shafarevich group.}
As $\Sha(\EC/K)[p^\infty]$ is assumed to be finite, it follows that the fine Tate--Shafarevich group and hence $\Sel_0(\EC/K)$ is finite, as well.
The assumption that $H^0(K_v,\EC[p^\infty])=0$ for all $v\in S$ implies that $H^2(K_v,\EC[p^\infty])=0$ for all $v\in S$.

Global Tate-duality now implies that $H^2(G_S(K),\EC[p^k])$ is uniformly bounded in $k$.
As $H^2(G_S(K),\EC[p^\infty])$ is divisible it follows that $H^2(G_S(K),\EC[p^\infty])=0$.
Note that $\EC(K)[p^\infty]=0$ due to the fact that $\EC$ is supersingular at $p$.
Thus, $\EC(K)[p^\infty]=0$.
The Euler-Poincare characteristic now implies that $H^1(G_S(K),\EC[p^\infty])$ has $\Z_p$-corank $2$. 
Applying the inflation-restriction exact sequence we obtain that $H^1(G_S(K_\infty),\EC[p^\infty])$ is of $\Lambda$-corank $2$.
Now \cite[Propositions~3 and 4]{greenberg} imply that $H^2(G_S(K_\infty),\EC[p^\infty])$ is $\Lambda$-cofree of corank zero.
Thus, $H^2(G_S(K_\infty),\EC[p^\infty])=0$.
\end{proof}

\section{Kobayashi Ranks in the Cotorsion Case}
\label{kobayashi rank}

\begin{definition}
Let $\mathcal{K}/\Q_p$ be a finite extension and denote the ring of integers of $\K$ by $\cO = \cO_{\mathcal{K}}$.
Let $\pi: M \to N$ be a homomorphism of finitely generated $\cO$-modules with finite kernel and cokernel.
Define the \emph{Kobayashi rank} of $\pi$ by
\[
\nabla (\pi) \coloneqq \length_{\cO}(\ker \pi) - \length_{\cO}(\coker \pi) + \rk_{\cO} N.
\]
If $(M_n)_{n\geq 1}$ is a projective system of finitely generated $\mathcal{O}$-modules and $\pi_n : M_n \to M_{n-1}$ has finite kernel and cokernel, then $\nabla M_n \coloneqq \nabla (\pi_n)$.
\end{definition}

Let us recall the map $\varphi_n$ in \eqref{eq: 2.1} and set $\cY_n = \coker(\varphi_n)$.
More precisely
\[
\cY_n = \coker\left(H^1(G_S(K_n), T_{\EC}) \xrightarrow{\varphi_n} \frac{H^1(K_{n, \p}, T_{\EC})}{\EC(K_{n, \p}) \otimes \Z_p} \times \frac{H^1(K_{n, \bar{\p}}, T_{\EC})}{\EC(K_{n, \bar{\p}}) \otimes \Z_p} \right).
\]
This yields the short exact sequence
\begin{equation}
\label{eq: y-Sel-fineSel}
0 \longrightarrow \cY_n \longrightarrow \Sel^\vee(\EC/K_n) \longrightarrow \Sel^\vee_0(\EC/K_n) \longrightarrow 0.
\end{equation}
To compute $\nabla \cY_n$, we need to make some more definitions.
First, set $H^1_{\Iw}(T_{\EC}) = \varprojlim_n H^1(G_S(K_n), T_{\EC})$ to denote the Iwasawa cohomology group associated to the $p$-adic Tate module of $\EC$.
Write 
\[
\cY'_n \coloneqq \coker\left( H^1_{\Iw}(T_{\EC})_{\Gamma_n} \longrightarrow \frac{H^1(K_{n, \p}, T_{\EC})}{\EC(K_{n, \p}) \otimes \Z_p} \times \frac{H^1(K_{n, \bar{\p}}, T_{\EC})}{\EC(K_{n, \bar{\p}}) \otimes \Z_p} \right).
\]
We introduce $\cY_n'$ to replace the finite-level global cohomology group a module obtained from the Iwasawa cohomology group, so that the transition maps in $n$ are easier to control.

\begin{lemma}
With notation introduced above $\nabla \cY_n = \nabla \cY'_n$.
\end{lemma}

\begin{proof}
The statement is obtained by imitating the proof of \cite[Lemma~10.6(i)]{kobayashi03}.
\end{proof}

We next enlarge the local condition at the ramified prime by keeping both signed quotients simultaneously.
More precisely, we define $\cY''_n$ as follows 
\[
\cY''_{n} \coloneqq \coker\left( H^1_{\Iw}(T_{\EC})_{\Gamma_n} \xrightarrow{\theta_n} \frac{H^1(K_{n, \p}, T_{\EC})}{H^1_{+}(K_{n,\p}, T_{\EC})} \times \frac{H^1(K_{n, \p}, T_{\EC})}{H^1_{-}(K_{n,\p}, T_{\EC})} \times \frac{H^1(K_{n, \bar{\p}}, T_{\EC})}{\EC(K_{n, \bar{\p}}) \otimes \Z_p} \right). 
\]
This allows us to compare the usual local quotient with the pair of signed local quotients using Lemma~\ref{decomposition}.
We have the following short exact sequence
\[
0 \longrightarrow \frac{H^1(K_{n, \p}, T_{\EC})}{\EC(K_{n, \p}) \otimes \Z_p} \times \frac{H^1(K_{n, \bar{\p}}, T_{\EC})}{\EC(K_{n, \bar{\p}}) \otimes \Z_p} \longrightarrow \frac{H^1(K_{n, \p}, T_{\EC})}{H^1_+(K_{n,\p}, T_{\EC})}\times \frac{H^1(K_{n, \p}, T_{\EC})}{H^1_-(K_{n,\p}, T_{\EC})} \times \frac{H^1(K_{n, \bar{\p}}, T_{\EC})}{\EC(K_{n, \bar{\p}}) \otimes \Z_p}  \longrightarrow \frac{H^1(K_{\p}, T_{\EC})}{\EC(K_{\p}) \otimes \Z_p} \longrightarrow 0.
\]
By local Tate duality, Lemma~\ref{decomposition} dualizes to a short exact sequence comparing the Greenberg quotient with the two signed quotients at $\mathfrak p$.
After adjoining the unchanged $\bar{\mathfrak p}$-factor and taking cokernels in the previous diagram, we obtain
\[
0 \longrightarrow \cY'_n \longrightarrow \cY''_{n} \longrightarrow \frac{H^1(K_{\p}, T_{\EC})}{\EC(K_{\p}) \otimes \Z_p} \longrightarrow 0. 
\]
Since $p=\p \bar{\p}$ in the imaginary quadratic field $K$, we know that $K_{\p} = K_{\bar{\p}} = \Q_p$.
Hence
\[
\frac{H^1(K_{\p}, T_{\EC})}{\EC(K_{\p}) \otimes \Z_p} \simeq \Z_p
\]
and we can conclude that
\begin{equation}
\label{nabla Yn prime}
\nabla \cY'_n = \nabla \cY''_n -1. 
\end{equation}

For every $n$, we define the following polynomials
\[
\widetilde{\omega}_n^{\pm}(T)= \frac{\omega_n^{\pm}(T)}{T}.
\]

Let $\boldsymbol{u}=(u_1, u_2)\in H^1_{\Iw}(T_{\EC})$,
then define
\[
\mathbf{F}_n(\boldsymbol{u}) = \begin{bmatrix}
    \widetilde{\omega}^+_n {\Col}^{-}(u_1) + \widetilde{\omega}^-_n {\Col}^{+}(u_1) & \widetilde{\omega}^+_n {\Col}^{-}(u_2) + \widetilde{\omega}^-_n {\Col}^{+}(u_2)\\
    \proj(u_1) & \proj(u_2)
\end{bmatrix} \in M_2(\Lambda)
\]
\textit{Although the Coleman maps were defined for local objects, by abuse of notation, we denote the composition of the global-to-local map followed by Coleman map by the same notation.}
We further define the matrices
\[
\underline{\Col}^{\pm}_n(\boldsymbol{u}) = \begin{bmatrix}
    \Col^{\pm}_{n}(u_1) & \Col_{n}^{\pm}(u_2)\\
    \proj_n(u_1) & \proj_n(u_2)
\end{bmatrix}.
\]
We further write $\underline{\Col}^{\pm}(\boldsymbol{u})$ to denote the projective limit of $\underline{\Col}^{\pm}_n(\boldsymbol{u})$.

\begin{lemma}
\label{determinant}
Fix $\bullet\in \{\pm\}$.
Suppose that $\Sel_{\bullet, \Gr}(\EC/K_\infty)$ is $\Lambda$-cotorsion.
Let $\boldsymbol{u}=(u_1,u_2) \in H^1_{\Iw}(T_\EC)$ be such that $H^1_{\Iw}(T_{\EC})/\langle u_1,u_2\rangle$ is $\Lambda$-torsion.
Then $\det(\underline{\Col}^{\bullet}(\boldsymbol{u}))\neq 0$. 
\end{lemma}

\begin{proof}
This follows directly from \eqref{eq: Poitou-Tate plus minus} and the cotorsion-ness assumption.
\end{proof}

\begin{lemma}
\label{lem:constants}
Let $\boldsymbol{u}\in H^1_{\Iw}(T_{\EC})$.
Fix an integer $n$ and let $m\le n$.
There exists $c_{m,n}\in \Q(\zeta_{p^m})^\times$ such that 
\[
\mathbf{F}_n(\boldsymbol{u})(\varepsilon_m)=\begin{pmatrix}
c_{m,n}\Col^\pm (u_1)(\varepsilon_m) & c_{m,n}\Col^\pm(u_2)(\varepsilon_m)\\
\proj(u_1)(\varepsilon_m)&\proj(u_2)(\varepsilon_m)
\end{pmatrix},
\]
where $\varepsilon_m = \zeta_{p^m}-1$ and the sign depends on the parity of $m$.
\end{lemma}

\begin{proof}
Note that for $m\ge 1$ exactly one of $\widetilde{\omega}_n^\pm(\varepsilon_m)=0$.
For $m=0$, note that $\Col^+(\boldsymbol{u})=\Col^-(\boldsymbol{u})$.
By definition $\varepsilon_0 = 0$.
Now, we calculate $\widetilde{\omega}_n^{\pm}(0)$ from first principles.
Recall
\[
\widetilde{\omega}_n^+(T) = \prod_{\substack{2 \leq i \leq n\\ i \ \text{even}}}\Phi_i(1+T) \text{ and } \widetilde{\omega}_n^-(T) = \prod_{\substack{1 \leq i \leq n\\ i \ \text{odd}}}\Phi_i(1+T)
\]
Now $\Phi_i(1) =p$, so $\widetilde{\omega}_n^+(0) = p^{\lfloor n/2 \rfloor}$ and $\widetilde{\omega}_n^-(0) = p^{\lceil n/2 \rceil}$.
Therefore, 
\[
\mathbf{F}_n(\boldsymbol{u})(0)=\begin{pmatrix}
c_{0,n}\Col(u_1)(0) & c_{0,n}\Col(u_2)(0)\\
\proj(u_1)(0) &\proj(u_2)(0)
\end{pmatrix} \text{ where } c_{0,n} = \widetilde{\omega}_n^+(0) + \widetilde{\omega}_n^-(0) \neq 0.
\]
This completes the proof.
\end{proof}

\begin{definition}
Let $A= \begin{bmatrix}
    a & c\\
    b & d
\end{bmatrix}$ be a $2\times 2$ matrix with coefficients in $\Lambda$.
It is called \emph{special relative to an integer $n$} if
\[
\Phi_m \mid \det(A) \text{ for } 0\leq m\leq n \Rightarrow \Phi_m\mid a,b \text{ or } \Phi_m\mid c,d. 
\]
\end{definition}

\begin{lemma}
\label{lemma 6.6}
{Fix $\bullet \in \{\pm\}$ and}
suppose that $\Sel_{\bullet, \Gr}(\EC/K_\infty)$ {is} $\Lambda$-cotorsion.
There exists $\mathbf{u}\in H^1_{\Iw}(T_{\EC})$ satisfying $H^1_{\Iw}(T_{\EC})/\langle u_1,u_2\rangle$ is $\Lambda$-torsion such that $\mathbf{F}_n(\mathbf{u})$ is a special matrix relative to $n$ for {every} $n\geq 0$ {satisfying $(-1)^n = \bullet$}.
\end{lemma}

\begin{proof}
This proof follows \cite[Proposition~4.7]{isik-lei} closely.
Let $\boldsymbol{\beta}$ be a basis of $H^1_{\Iw}(T_{\EC})$.
Define
\[
\mathcal{S}_n^{\bullet} = \{0 \leq m \leq n : \ \Phi_m \mid \det(\mathbf{F}_n(\boldsymbol{\beta})) \text{ and } (-1)^m = \bullet\}.
\]
Let $\mathcal{S}^{\bullet}_\infty=\bigcup _n\mathcal{S}^{\bullet}_n$.
Let $n\ge 0$ be an integer and $0\le m\le n$ in $\mathcal{S}^\bullet_n$.
By Lemma~\ref{lem:constants}
\[
\mathbf{F}_n(\boldsymbol{\beta})(\varepsilon_m)=\begin{pmatrix}
        c_{m,n}\Col^\bullet (\beta_1) (\varepsilon_m)  &c_{m,n}\Col^{\bullet}(\beta_2)(\varepsilon_m)\\
        \proj(\beta_1)(\varepsilon_m)&\proj(\beta_2)(\varepsilon_m).
    \end{pmatrix}
    \]
    {Evaluating at $T=\varepsilon_m$, we have $\Phi_m(1+\varepsilon_m) = \Phi_m(\zeta_{p^m})=0$.}
    Thus, 
    \[
    \det(\mathbf{F}_n(\boldsymbol{\beta})(\varepsilon_m))= c_{m,n} \det([\underline{\Col}_n^{\bullet}(\boldsymbol{\beta})(\varepsilon_m)]) = 0.
    \]
    In particular, $\det([\underline{\Col}^{\bullet}(\boldsymbol{\beta})(\varepsilon_m)]) = 0$. 
    {By Lemma~\ref{determinant}, we know that $\det(\underline{\Col}^{\bullet}(\boldsymbol{\beta}))\neq 0$; this means the vanishing can happen at finitely many cyclotomic points.
    In particular, $S^\bullet_{\infty}$ is finite.}
    
    For each $\mathbf{F}_n(\boldsymbol{\beta})(\varepsilon_m)$ as above, there exists an invertible  matrix $B_m$ with coefficients in $\Q_p(\zeta_{p^m})$ such that 
    \[
    \mathbf{F}_n(\boldsymbol{\beta})(\varepsilon_m)B_m=\begin{pmatrix} 0 & * \\
    0 & *
    \end{pmatrix},
    \] 
    where the $*$ entries are non-zero.
    The rest of the proof is analogous to \cite{isik-lei} and we can find a matrix $B = \begin{bmatrix} a & b \\ c& d\end{bmatrix}$ such that 
    \begin{itemize}
        \item[$\star$] $\mathbf{F}_n(\boldsymbol{\beta})B \equiv [0] \pmod{\Phi_m}$ if $\mathbf{F}_n(\boldsymbol{\beta}) = [0] \pmod{\Phi_m}$.
        \item[$\star$] $\mathbf{F}_n(\boldsymbol{\beta})B(\varepsilon_m)$ is invertible if $\Phi_m \nmid \det(\mathbf{F}_n(\boldsymbol{\beta}))$.
        \item[$\star$] $\mathbf{F}_n(\boldsymbol{\beta})B \equiv \begin{bmatrix}
            0 & * \\ 0 & *
        \end{bmatrix} \pmod{\Phi_m}$ for all $m\in \mathcal{S}^{\bullet}_\infty$.
    \end{itemize}
    Finally, we can choose $\boldsymbol{u} = (a \beta_1 + b\beta_2, c \beta_1 + d\beta_2)$.
    \end{proof}

Recall that for a matrix $A\in M_{2}(\Lambda)$ and a positive integer $n$, we write
$\langle A\rangle_n$ to denote the $\Lambda_n$-module generated by the columns of $A$ modulo $\omega_n$ and define
\[
A_{n} = \frac{\Lambda^2_n}{\langle A \rangle_n}.
\]
If $A$ is a special matrix relative to $n$ and $\Phi_n\nmid \det(A)$ then $\nabla A_{n}$ is well-defined.
Writing $\varepsilon_n = \zeta_{p^n} -1$, we further know that
\begin{equation}
    \label{nable}\nabla A_{n} = \ord_{\varepsilon_n} \det(A(\varepsilon_n)).
\end{equation}
We refer the reader to \cite[Theorem~3.6]{isik-lei} for a proof of this assertion.

We define
\[
M_n = \frac{\Lambda^2_n}{\langle \mathbf{F}_n (\mathbf{\beta})\rangle}_n \text{ and } \bar{M}_{n-1} = \frac{\Lambda^2_{n-1}}{\langle \mathbf{F}_n (\mathbf{\beta})\rangle}_{n-1} \text{ for all }n\geq 1.
\]
Now, we may choose $\mathbf{u}$ as in Lemma~\ref{lemma 6.6} and define \[
M^{\boldsymbol{u}}_{n} = \frac{\Lambda^2_n}{\langle \mathbf{F}_n (\mathbf{u})\rangle}_n \text{ and } \bar{M}^{\boldsymbol{u}}_{n-1} = \frac{\Lambda^2_{n-1}}{\langle \mathbf{F}_n (\mathbf{u})\rangle}_{n-1} \text{ for all }n\geq 1.
\]

\begin{lemma}
\label{6.7}
Fix $\bullet\in \{\pm\}$ and suppose that the Selmer group $\Sel_{\bullet, \Gr}(\EC/K_\infty)$ is $\Lambda$-cotorsion.
Let $\boldsymbol{u}$ be chosen as in Lemma~\ref{lemma 6.6}.
Then for all $n\gg 0$ satisfying $(-1)^n = \bullet$, the following equality holds
\[
\nabla M^{\boldsymbol{u}}_n = 
    \deg\widetilde{\omega}^{-\bullet}_{n}+ \ord_{\varepsilon_n}\left(\det [\underline{\Col}^{\bullet}(\mathbf{u})(\varepsilon_n)]\right).
\]
\end{lemma}

\begin{proof}
Note that $\widetilde{\omega}_n^{\bullet}(\varepsilon_n)=0$ where sign of $(-1)^n = \bullet$.
Thus, we calculate
\begin{align*}
\det(\mathbf{F}_n(\mathbf{u})(\varepsilon_n)) &= \det \begin{bmatrix}
    \widetilde{\omega}^{-\bullet}_n(\varepsilon_n) {\Col}^{\bullet}(u_1)(\varepsilon_n) & \widetilde{\omega}^{-\bullet}_n(\varepsilon_n) {\Col}^{\bullet}(u_2)(\varepsilon_n) \\
    \proj(u_1)(\varepsilon_n) & \proj(u_2)(\varepsilon_n)
\end{bmatrix}\\
& = \widetilde{\omega}^{-\bullet}_n(\varepsilon_n) \det \begin{bmatrix}
     {\Col}^{\bullet}(u_1)(\varepsilon_n) & {\Col}^{\bullet}(u_2)(\varepsilon_n) \\
    \proj(u_1)(\varepsilon_n) & \proj(u_2) (\varepsilon_n)
\end{bmatrix} =: \widetilde{\omega}^{-\bullet}_n(\varepsilon_n) \det [\underline{\Col}^\bullet(\mathbf{u})(\varepsilon_n)]
\end{align*}
In view of \cite[Theorem~3.6]{isik-lei} we need to check that $\nabla M_n$ is well-defined.
Lemma~\ref{lemma 6.6} guarantees that $\det(\underline{\Col}^{\bullet}(\boldsymbol{u}))\neq 0$.
Since $\widetilde{\omega}^{-\bullet}_n(\varepsilon_n) \neq 0$ when $(-1)^n = \bullet$, we conclude that $\Phi_n \nmid \det(\mathbf{F}_n(\boldsymbol{u}))$ for $n\gg 0$.
The claim follows from \eqref{nable} {upon noting that $\ord_{\varepsilon_n}\widetilde{\omega}_n^{-\bullet}(\varepsilon_n) = \deg \widetilde{\omega}_n^{-\bullet}$}.
\end{proof}
Define 
\[
\mathcal{Y}'''_n=\coker\left (\langle u_1,u_2\rangle _n \longrightarrow \frac{H^1(K_{n, \p}, T_{\EC})}{H^1_{+}(K_{n,\p}, T_{\EC})} \times \frac{H^1(K_{n, \p}, T_{\EC})}{H^1_{-}(K_{n,\p}, T_{\EC})} \times \frac{H^1(K_{n, \bar{\p}}, T_{\EC})}{\EC(K_{n, \bar{\p}}) \otimes \Z_p} \right) .
\]
By Lemma~\ref{determinant} we know that  $\det(\underline{\Col}^{\bullet}(\beta))\neq 0 $.
Hence, for all sufficiently large $n$ with $(-1)^n=\bullet$, the induced map on the new $\Phi_n$-component is injective.
Therefore the possible kernel of
\[
\frac{H^1_{\Iw}(T_E)_{\Gamma_n}}{\langle u_1,u_2\rangle_n} \longrightarrow \mathcal{Y}_n''' \longrightarrow \mathcal{Y}_n'' \longrightarrow  0
\]
has no new $\Phi_n$-component and hence does not contribute to the Kobayashi rank.
Recall that there was a matrix $B$ such that $\boldsymbol{\beta}B=\boldsymbol{u}$, where $B$ is a matrix with non-zero determinant.  
It follows that
\[
\nabla \mathcal{Y}''_n=\nabla \mathcal {Y}_n'''-\nabla \left( \frac{\Lambda_n^2}{\langle B\rangle_n} \right).
\]

By \cite[Lemma~10.5(ii)]{kobayashi03} we know that
\[
\nabla\left( \frac{\Lambda_n^2}{\langle B\rangle_n} \right) = \ord_{\varepsilon_n} \det(B).
\]
For $\K =  K_{\p}$, we further know from \cite[Propositions~2.2 and 2.3]{kim13} that
\[
(\EC^{\pm}(\K_{\infty}) \otimes \Q_p/\Z_p)^\vee \simeq \Lambda.
\]
Using the construction of the Coleman maps we have 
\[
\frac{H^1(\K_n, T_{\EC})}{H^1_{\pm}(\K_{n}, T_{\EC})} \simeq \Lambda^{\pm}_{n}.
\]

Define the maps

\begin{align*}
    f_n & : \Lambda^+_{n} \times \Lambda^-_{n} \times \Lambda_n  \longrightarrow \Lambda_n^2 & \text{ given by } (x,y,z)  \mapsto (\widetilde{\omega}^-_nx + \widetilde{\omega}^+_ny, z )   \\
    g_n & : \Z_p  \longrightarrow \Lambda^+_{n} \times \Lambda^-_{n} \times \Lambda_n & \text{ given by } (\alpha)  \mapsto (\widetilde{\omega}^+_n \alpha , - \widetilde{\omega}^-_n \alpha, 0). 
\end{align*}The map $f_n$ encodes the passage from the pair of signed local quotients to the ordinary local quotient, while $g_n$ describes the kernel of this map.
We further define the reduction of these level-$n$ maps to level $n-1$;
\begin{align*}
    \bar{f}_n & : \Lambda^+_{n-1} \times \Lambda^-_{n-1} \times \Lambda_{n-1}  \longrightarrow \Lambda_{n-1}^2 & \text{ given by } (x,y,z)  \mapsto (\overline{\widetilde{\omega}^-_n}x + \overline{\widetilde{\omega}^+_n} y, z )   \\
    \bar{g}_n & : \Z_p  \longrightarrow \Lambda^+_{n-1} \times \Lambda^-_{n-1} \times \Lambda_{n-1} & \text{ given by } (\alpha)  \mapsto (\overline{\widetilde{\omega}^+_n} \alpha , - \overline{\widetilde{\omega}^-_n} \alpha, 0). 
\end{align*}
The following commutative diagram is now immediate.
\begin{center}
\begin{tikzcd}
    0 \arrow[r] & \Z_p \arrow[r, "g_n"]\arrow[d, equal] & \Lambda^+_{n} \times \Lambda^-_{n} \times \Lambda_n \arrow[r, "f_n"] \arrow[d, "\text{proj}"]& \Lambda^2_n \arrow[d, "\text{proj}"]\arrow[r]& \Lambda_n/ \langle \widetilde{\omega}^+_n, \widetilde{\omega}^-_n \rangle \arrow[d, equal]\arrow[r]& 0\\
     0 \arrow[r] &  \Z_p \arrow[r, "\bar{g}_{n}"] & \Lambda^+_{n-1} \times \Lambda^-_{n-1} \times \Lambda_{n-1} \arrow[r, "\bar{f}_{n}"] & \Lambda^2_{n-1} \arrow[r] & \Lambda_{n-1}/\langle \widetilde{\omega}^+_{n}, \widetilde{\omega}^-_{n} \rangle \arrow[r] &0
\end{tikzcd}
\end{center}
When we write $\widetilde{\omega}_n^{\pm}$ in the bottom right corner of the diagram, we mean their images under the natural projection $\Lambda\to \Lambda_{n-1}.$
Thus, $\Lambda_{n-1}/\langle \widetilde{\omega}^+_{n}, \widetilde{\omega}^-_{n} \rangle$ really means $\Lambda_{n-1}/\langle \overline{\widetilde{\omega}^+_{n}}, \overline{\widetilde{\omega}^-_{n}} \rangle$.
We often write $\Lambda_{n-1}/\langle \widetilde{\omega}^+_{n}, \widetilde{\omega}^-_{n} \rangle_{n-1}$ for greater clarity.
The equality of the rightmost maps is explained via \cite[Lemma~10.7(i)]{kobayashi03}.
We have the following composition of maps
\[
H^1_{\Iw}(T_{\EC}) \simeq \Lambda^2 \xrightarrow{u_n} \frac{H^1(K_{n, \p}, T_{\EC})}{H^1_{+}(K_{n,\p}, T_{\EC})} \times \frac{H^1(K_{n, \p}, T_{\EC})}{H^1_{-}(K_{n,\p}, T_{\EC})} \times \frac{H^1(K_{n, \bar{\p}}, T_{\EC})}{\EC(K_{n, \bar{\p}}) \otimes \Z_p} \xrightarrow{f_n} \Lambda^2_n.
\]

\begin{lemma}
Keep the notation introduced above.
Let 
\[
\widetilde{\theta}_n: H^1_{\Iw}(T_{\EC}) \to \frac{H^1(K_{n, \p}, T_{\EC})}{H^1_{+}(K_{n,\p}, T_{\EC})} \times \frac{H^1(K_{n, \p}, T_{\EC})}{H^1_{-}(K_{n,\p}, T_{\EC})} \times \frac{H^1(K_{n, \bar{\p}}, T_{\EC})}{\EC(K_{n, \bar{\p}}) \otimes \Z_p}
\]
be the morphism induced by $\theta_n$.
Then $\Image(\widetilde{\theta}_n) \cap \Image(g_n) = 0$ and $\Image(\overline{\widetilde{\theta}_{n}}) \cap \Image(\bar{g}_{n}) =0$.
\end{lemma}

\begin{proof}
Let $\mathbf{v} = (v_m)_m$ be an element of $H^1_{\Iw}(T_{\EC})$ and suppose that $\widetilde{\theta}_n(\mathbf{v})\in \Image(g_n)$.
We may write
\[
u_n(\mathbf{v}) = (v^+, v^-, 0).
\]
Note that $v^\pm\pmod T$ is the image of $v^\pm$ under the natural map
\[\frac{H^1(K_{n,\p},T_\EC)}{H^1_\pm(K_{n,\p},T_\EC)} \longrightarrow \frac{H^1(K_\p,T_{\EC})}
{H^1_\pm(K_\p,T_{\EC})}\cong \Lambda_0^\pm\cong \Lambda/T.\]
In particular, $v^+\equiv v^-\pmod T$.
Suppose that $u_n(\mathbf{v}) = g_n(\alpha)$.
Then
\[
(v^+, v^-,0) = (\widetilde{\omega}_n^+\alpha, -\widetilde{\omega}_n^-\alpha, 0) \text{ for some }\alpha\in \Z_p.
\]
In particular, $\widetilde{\omega}_n^+(T)\alpha\equiv -\widetilde{\omega}_n^-(T)\alpha\pmod{T}$.
Since $\widetilde{\omega}_n^{\pm}(0)$ are explicit non-zero powers of $p$, we note that $\widetilde{\omega}_n^+(0)+ \widetilde{\omega}_n^-(0)$ is non-zero in $\Z_p$.
The congruence forces $\alpha =0$.
\end{proof}

Quotienting the two rows of the preceding commutative diagram by the images of $\widetilde{\theta}_n$ and $\overline{\widetilde{\theta}_n}(\boldsymbol{u})$, we obtain
\begin{center}
\begin{tikzcd}
    0 \arrow[r] & \Z_p \arrow[r]\arrow[d, equal] & \cY_n''' \arrow[r] \arrow[d]& M^{\boldsymbol{u}}_n \arrow[d]\arrow[r]& \Lambda_n/ \langle \widetilde{\omega}^+_n, \widetilde{\omega}^-_n \rangle \arrow[d, equal]\arrow[r]& 0\\
     0 \arrow[r] &  \Z_p \arrow[r] & \cY_{n-1}''' \arrow[r] & \bar{M}^{\boldsymbol{u}}_
     {n-1} \arrow[r] & \Lambda_{n-1}/\langle \widetilde{\omega}^+_{n}, \widetilde{\omega}^-_{n} \rangle \arrow[r] &0.
\end{tikzcd}
\end{center}
Moreover, we can conclude that
\[
\nabla \cY_n' = \nabla M^{\boldsymbol{u}}_n-\ord_{\varepsilon_n}(\det(B)(\varepsilon_n)).
\]
Indeed, the leftmost vertical map on $\Z_p$ is identity, so its Kobayashi rank is $1$.
The rightmost terms are finite and their contribution is 0.
By additivity of Kobayashi ranks in the diagram, we get
\[
\nabla \cY_n^{'''} = 1 + \nabla M^{\boldsymbol{u}}_n.
\]
The above claim now follows from \eqref{nabla Yn prime} which asserts that $\nabla \cY_n' = \nabla \cY_n^{''}-1=\nabla \cY_n'''-\nabla (\Lambda_n^2/\langle B\rangle_n)-1$.
\textit{It is pertinent to point out that $\nabla M_n$ is used to denote the Kobayashi rank of the map $M_n \to \bar{M}_n$ induced by reduction module $\omega_{n-1}$ even though it might appear to be arising from $M_n \to M_{n-1}$.}

Lemma~\ref{6.7} gives
\[
\nabla M^{\boldsymbol{u}}_n =  \deg\widetilde{\omega}^{-\bullet}_{n}+ \ord_{\varepsilon_n}\left(\det [\underline{\Col}^{\bullet}(\mathbf{u})(\varepsilon_n)]\right).
\]
Since $\boldsymbol{u} = \boldsymbol{\beta}B$, we know that $[\underline{\Col}^{\bullet}(\boldsymbol{u})] = [\underline{\Col}^{\bullet}(\boldsymbol{\beta})] B$.
Taking determinants, we can see that
\[
\ord_{\varepsilon_n}(\det [\underline{\Col}^{\bullet}(\boldsymbol{u})(\varepsilon_n)]) - \ord_{\varepsilon_n} (\det B(\varepsilon_n)) = \ord_{\varepsilon_n}(\det [\underline{\Col}^{\bullet}(\boldsymbol{\beta})(\varepsilon_n)]).
\]
Consequently,
\begin{equation}
\label{nabla Mn}
\nabla \cY'_n = \deg\widetilde{\omega}^{-\bullet}_{n}+ \ord_{\varepsilon_n}\left(\det [\underline{\Col}^\bullet(\boldsymbol{\beta})(\varepsilon_n)]\right)
\end{equation}
for all $n$ such that the sign of $(-1)^n = \bullet$.

\begin{theorem}
\label{comp}
Fix $\bullet\in \{\pm\}$.
Suppose that $\Sel^\vee_{\bullet, \Gr}(\EC/K_\infty)$ is $\Lambda$-torsion with Iwasawa invariants $\lambda_{\bullet}$, $\mu_{\bullet}$.
Then for all $n$ large enough, with $(-1)^n = \bullet$, the following equality holds
\[
\nabla \Sel^\vee(\EC/K_n) =
\deg\widetilde{\omega}^{-\bullet}_{n} + \lambda_{\bullet} + \phi(p^n)\mu_{\bullet}.
\]
\end{theorem}

\begin{proof}
Starting with the defining exact sequence \eqref{eq: y-Sel-fineSel} we know that
\[
\nabla \Sel^\vee(\EC/K_n) = \nabla \cY_n + \nabla \Sel^\vee_0(\EC/K_n). 
\]
Previously, we have shown that
\[
\nabla \cY_n = \nabla \cY'_n
\]
which was computed in \eqref{nabla Mn}.
On the other hand, since we have a control theorem for fine Selmer groups \cite[Theorem~1.1]{lim2020control}, we know by \cite[Lemma~10.5(ii)]{kobayashi03} that for all $n$ large enough
\[
\nabla \Sel^\vee_0(\EC/K_n) = \ord_{\varepsilon_n} f_0(\varepsilon_n) = \lambda_0 + \phi(p^n)\mu_0.
\]
Here, $f_0$ is the characteristic polynomial of $\Sel^\vee_0(\EC/K_\infty)$ and $\lambda_0$, $\mu_0$ are the Iwasawa invariants associated with the $\Sel^\vee_0(\EC/K_\infty)$.

Next, we consider the exact sequence coming from Poitou--Tate
\[
H^1_{\Iw}(T_{\EC}) \longrightarrow \frac{H^1(K_{\infty, \p}, T_{\EC})}{H^1_{\bullet}(K_{\infty,\p}, T_{\EC})} \times \frac{H^1(K_{\infty, \bar{\p}}, T_{\EC})}{\EC(K_{\infty, \bar{\p}}) \otimes \Z_p} \longrightarrow \Sel^{\vee}_{\bullet, \Gr}(\EC/K_\infty) \longrightarrow \Sel^{\vee}_{0}(\EC/K_\infty) \longrightarrow 0.
\]
Since the second term above is isomorphic to $\Lambda^2$, we obtain the short exact sequence
\[
0 \longrightarrow \frac{\Lambda^2}{[\underline{\Col^{\bullet}}(\boldsymbol{\beta})]} \longrightarrow \Sel^{\vee}_{\bullet, \Gr}(\EC/K_\infty) \longrightarrow \Sel^{\vee}_{0}(\EC/K_\infty) \longrightarrow 0.
\]
Note that each term above is $\Lambda$-torsion and since characteristic polynomials behave well in short exact sequences, we deduce that
\[
(f_{\bullet}) = (f_0 \times \det[\underline{\Col^{\bullet}}(\boldsymbol{\beta})]),
\]
where $f_{\bullet}$ is the characteristic element of $\Sel^\vee_{\bullet, \Gr}(\EC/K_\infty)$.

Then, we can write
\begin{align*}
    \nabla \Sel^\vee(\EC/K_n) & = \deg\widetilde{\omega}^{-\bullet}_{n}+ \ord_{\varepsilon_n}\left(\det [\underline{\Col}^\bullet(\boldsymbol{\beta})(\varepsilon_n)]\right) + \ord_{\varepsilon_n} f_0(\varepsilon_n) \\
    & = \deg\widetilde{\omega}^{-\bullet}_{n} + \ord_{\varepsilon_n} f_{\bullet}(\varepsilon_n) \\
    & =  \deg\widetilde{\omega}^{-\bullet}_{n} + \lambda_{\bullet} + \phi(p^n)\mu_{\bullet}.
\end{align*}
For writing the last equality we once again use \cite[Lemma~10.5(ii)]{kobayashi03}.
\end{proof}

\begin{lemma}
\label{rank-nonysense}
Fix $\bullet\in \{\pm\}$.
Assume that $\Sel_{\bullet,\Gr}(\EC/K_\infty)$ is cotorsion.
If $\Sel_{-\bullet,\Gr}(\EC/K_\infty)$ is not cotorsion, then there is an $r_\bullet$ such that for all $n\gg 0$
\[
\rk(\EC/K_n)=\deg(\widetilde{\omega^{-\bullet}_n})+r_\bullet.
\]
\end{lemma}

\begin{proof}
For $n\geq 1$, let 
\[
e_n=\frac{\rk(\EC(K_n))-\rk(\EC(K_{n-1}))}{\phi(p^n)}.
\]

\noindent \textit{Claim:} If $(-1)^n = \bullet$, then $e_n=0$ for $n\gg 0$.

\noindent \textit{Justification:}
By Lemma~\ref{control} and the assumption that $\Sha(\EC/K_n)[p^\infty]$ is finite for all $n$, we know that 
\[
\rk(\EC/K_n)\ge s\deg(\widetilde{\omega}^{-\bullet}_n) + O(1)
\]
where $s = \rk_{\Lambda} \Sel_{-\bullet, \Gr}^\vee(\EC/K_\infty)\geq 1$ and $O(1)$ is an absolute constant independent of $n$ (but possibly negative).
The image of the localization map
\[
\EC(K_n)\otimes \Q_p/\Z_p\to \EC(K_{n,\p})\otimes \Q_p/\Z_p
\]
contains $\EC(K_{n,\p})^{-\bullet}\otimes \Q_p/\Z_p$.
We have a decomposition
\[
\EC(K_n)\otimes \Q_p/\Z_p = ((\EC(K_n)\otimes \Q_p/\Z_p) \cap \Sel_{-\bullet,\Gr}(\EC/K_n)) + ((\EC(K_n)\otimes \Q_p/\Z_p) \cap \Sel_{\bullet,\Gr}(\EC/K_n)).
\]
The above decomposition and the fact that $\Sel_{\bullet,\Gr}(\EC/K_\infty)$ is cotorsion proves the claim.

Since $s\geq 1$, we know that the Mordell--Weil rank does \textit{not} stabilize in $K_\infty$.
Since $e_n = 0$ for $n\gg 0$ when $(-1)^n =\bullet$, it forces that $e_n>0$ for $n\gg0$ when $(-1)^n = -\bullet$.

\noindent \textit{Claim:} If $(-1)^n = -\bullet$, then $e_n=1$ for $n\gg 0$.

\noindent \textit{Justification:}
Suppose that $e_n\ge 2$.
Then $\EC(K_n)\otimes \Q_p$ contains $\Q_p[T]/\Phi_n\oplus \Q_p[T]/\Phi_n$.
As $\EC(K_{n,\p})\otimes \Q_p/\Z_p$ contains only one copy of $\Q_p[T]/\Phi_n$, this means $\Sel_{0,\Gr}(\EC/K_n)$ has corank at least $\phi(p^n)$.
But $\Sel_{0,\Gr}(\EC/K_n)\subset \Sel_{\bullet,\Gr}(\EC/K_n)$; so, this can only happen for finitely many $n$.
Thus $e_n=1$ for $n\gg 0$.
\end{proof}

\begin{corollary}
\label{bullet nabla}
Fix $\bullet\in \{\pm\}$.
Suppose that $\Sel^\vee_{\bullet, \Gr}(\EC/K_\infty)$ is $\Lambda$-torsion.
Define 
\[
r_{\bullet} = \begin{cases}
    \rk(\EC(K_\infty)) \quad &\text{if } \Sel_{-\bullet,\Gr}(\EC/K_\infty) \text{ is cotorsion}\\
    \rk(\EC(K_n))-\deg(\widetilde{\omega}_n^{-\bullet}) \quad & \text {otherwise (for } n\gg 0). 
\end{cases}
\]
Then for all $n$ large enough with $(-1)^n = \bullet$, 
\[
\nabla \Sha(\EC/K_n)[p^\infty]^\vee = \begin{cases}
\deg\widetilde{\omega}^{-\bullet}_{n} + (\lambda_{\bullet}-r_\bullet) + \phi(p^n)\mu_{\bullet} \quad &\text{if } \Sel_{-\bullet,\Gr}(\EC/K_\infty) \text { is cotorsion}\\
 (\lambda_{\bullet}-r_\bullet) + \phi(p^n)\mu_{\bullet} \quad &\text{else}.\end{cases}
\]
\end{corollary}

\begin{proof}
By taking Pontryagin duals of the usual short exact sequence
\[
0 \to \Sha(\EC/K_n)[p^\infty]^\vee \to \Sel^\vee(\EC/K_n) \to (\EC(K_n) \otimes \Q_p/\Z_p)^\vee \to 0,
\]
we note that
\[
\nabla \Sha(\EC/K_n)[p^\infty]^\vee = \nabla \Sel^\vee(\EC/K_n) - \nabla (\EC(K_n) \otimes \Q_p/\Z_p)^\vee.
\]
If $\Sel^\vee_{-\bullet,\Gr}$ is also torsion, Theorem~\ref{rank-condition} implies that the Mordell–Weil ranks are eventually constant and equal to $r_{\bullet}$.
Using Theorem~\ref{comp},
\[
\nabla\Sha(E/K_n)[p^\infty]^\vee = \deg\widetilde\omega_n^{-\bullet} +(\lambda_\bullet-r_\bullet) +\phi(p^n)\mu_\bullet.
\]
On the other hand, if $\Sel^{\vee}_{-\bullet,\Gr}$ is not $\Lambda$-torsion, Lemma~\ref{rank-nonysense} gives
\[
\rk \EC(K_n) = \deg\widetilde\omega_n^{-\bullet}+r_\bullet.
\]
Therefore Theorem~\ref{comp} yields
\begin{align*}
\nabla\Sha(\EC/K_n)[p^\infty]^\vee &= \deg\widetilde\omega_n^{-\bullet} +\lambda_\bullet+\phi(p^n)\mu_\bullet - (\deg\widetilde\omega_n^{-\bullet}+r_\bullet)\\
&= (\lambda_\bullet-r_\bullet)+\phi(p^n)\mu_\bullet. \qedhere
\end{align*}
\end{proof}

We give the asymptotic growth formula for $\Sha(\EC/K_n)[p^\infty]$.

\begin{corollary}
\label{sha growth cotorsion}
Suppose that both $\Sel^\vee_{\pm, \Gr}(\EC/K_\infty)$ are $\Lambda$-torsion with Iwasawa invariants $\lambda_{\pm}$, $\mu_{\pm}$.
Define $\widetilde{\lambda} = \frac{(\lambda_+ + \lambda_-) -1}{2}$ and
\[
\widetilde{\mu} = \begin{cases}
    \left(\frac{p}{p^2-1} + \frac{p\mu_+ + \mu_-}{p+1} \right) & \text{ if $n$ is even,} \\
    \left(\frac{p}{p^2-1} + \frac{\mu_+ + p\mu_-}{p+1} \right) & \text{ if $n$ is odd.} 
\end{cases}
\]
Then 
\[
\val_p \left(\abs{\Sha(\EC/K_n)[p^\infty]}\right) = (\widetilde{\lambda} - \rk \EC(K_\infty)) n  + \widetilde{\mu} p^n + \nu \text{ for } n\gg0.
\]
\end{corollary}

\begin{proof}
Writing $v_n = \val_p \Sha(\EC/K_n)[p^\infty]$ and noting that the Pontryagin dual of $\Sha(\EC/K_n)[p^\infty]$ is a finite $\Z_p$-module, we have
\[
\nabla \Sha(\EC/K_n)[p^\infty]^\vee = v_n - v_{n-1}.
\]
Since both signed Selmer groups are $\Lambda$-cotorsion, we know from Theorem~\ref{rank-condition} that the Mordell--Weil rank stabilizes and $r = \rk\EC(K_\infty)$.
By Corollary~\ref{bullet nabla} we conclude that for $m\gg0$
\[
    a_m = v_{m} - v_{m-1} = \begin{cases}
\deg\widetilde{\omega}^{-}_{m} + (\lambda_{+}-r) + \phi(p^m)\mu_{+} \text{ if } m \text{ is even},\\
\deg\widetilde{\omega}^{+}_{m} + (\lambda_{-}-r) + \phi(p^m)\mu_{-} \text{ if } m \text{ is odd}.
\end{cases}
\]
Now we use the definition of the signed cyclotomic polynomials to calculate $\deg\widetilde{\omega}_m^{\pm}$.
Recall that
\begin{equation}
\label{opposite parity summing Euler totient}
\begin{split}
    \deg\widetilde{\omega}_m^{-} = \sum_{\substack{1 \leq j \leq m\\ j \text{ odd}}} \phi(p^j) & = (p-1)(1 + p^2 + \cdots + p^{m-2}) = \frac{p^{m}-1}{p+1} \quad \text{ when } m \text{ is even},\\
    \deg\widetilde{\omega}_m^{+} = \sum_{\substack{1 \leq j \leq m\\ j \text{ even}}} \phi(p^j) & = p(p-1)(1 + p^2 + \cdots + p^{m-3}) = \frac{p^m-p}{p+1} \quad \text{ when } m \text{ is odd}.
\end{split}
\end{equation}
If for all $m\geq N$, we know that $v_m - v_{m-1} = a_m$, then
\[
v_n = \sum_{m=N}^{n} a_m + v_{N-1} = \sum_{m=1}^n a_m + \left(v_{N-1} - \sum_{m=1}^{N-1} a_m\right) = \sum_{m=1}^n a_m + \nu.
\]
Writing 
\[
q_m = \begin{cases}
    \deg \widetilde{\omega}_m^{-} & \text{ if $m$ is even},\\
    \deg \widetilde{\omega}_m^{+} & \text{ if $m$ is odd},\end{cases}
\]
and $Q_n = \sum_{m=1}^n q_m$,  we calculate that
\begin{equation}
\label{some expression for vn}
v_n = Q_n + \left\lfloor \frac{n}{2}\right\rfloor(\lambda_+ - r) + \left\lceil \frac{n}{2}\right\rceil(\lambda_- - r) + \mu_+ \sum_{\substack{1 \leq m \leq n\\ m \text{ even}}} \phi(p^m) + \mu_- \sum_{\substack{1 \leq m \leq n\\ m \text{ odd}}}  \phi(p^m) + \nu.
\end{equation}

We can simplify the terms further.
Suppose that $n=2k$ (i.e., even).
Then
\begin{equation}
\label{maybe more precise for even n}
Q_n = \sum_{i=1}^k q_{2i-1} + q_{2i} = \sum_{i=1}^k (p^{2i-1}-1) = \frac{p(p^n -1)}{p^2-1} - \frac{n}{2}. 
\end{equation}
On the other hand, when $n=2k+1$ (i.e., odd) we have
\begin{equation}
\label{maybe more precise for odd n}
Q_n = Q_{2k} + q_{2k+1} = \frac{p(p^{2k} -1)}{p^2-1} - k + \frac{p^{2k+1}-p}{p+1} = \frac{p^{n+1}-p^2}{p^2-1} - \left\lfloor\frac{n}{2}\right\rfloor. 
\end{equation}
So, in either parity
\begin{equation}
\label{parity Qn}
Q_n = \left( \frac{p}{p^2-1}\right)p^n - \frac{n}{2} + O(1).
\end{equation}
Analogous to \eqref{opposite parity summing Euler totient} we can also calculate
\begin{equation}
\label{the other sums}
\begin{split}
\sum_{\substack{1 \leq m \leq n\\ m \text{ even}}} \phi(p^m) & = p(p-1)(1 + p^2 + \cdots + p^{n-2}) = \frac{p(p^{n}-1)}{p+1} \quad \text{ when } n \text{ is even},\\
\sum_{\substack{1 \leq m \leq n\\ m \text{ odd}}} \phi(p^m) & = (p-1)(1 + p^2 + \cdots + p^{n-1}) = \frac{p^{n+1}-1}{p+1} \quad \text{ when } n \text{ is odd}.    
\end{split}    
\end{equation}
It follows from plugging the values obtained in \eqref{parity Qn} and \eqref{the other sums} into \eqref{some expression for vn} that the $p^n$ coefficient of $v_n$ has the following shape
\[
\widetilde{\mu} = \begin{cases}
    \left(\frac{p}{p^2-1} + \frac{p\mu_+ + \mu_-}{p+1} \right) & \text{ if $n$ is even,} \\
    \left(\frac{p}{p^2-1} + \frac{\mu_+ + p\mu_-}{p+1} \right) & \text{ if $n$ is odd.} 
\end{cases}
\]
The coefficient of $n$ can be obtained by substituting \eqref{maybe more precise for even n} or \eqref{maybe more precise for odd n} into \eqref{some expression for vn} (depending on parity) and noting
\begin{align*}
-\frac{n}{2} + \frac{n}{2} (\lambda_+ - r) + \frac{n}{2} (\lambda_- - r) & = \frac{n(\lambda_+ + \lambda_- 2r -1)}{2} & \text{ when }n \text{ is even,}\\
-\frac{n-1}{2} + \frac{n-1}{2} (\lambda_+ - r) + \frac{n+1}{2} (\lambda_- - r) &= \frac{n(\lambda_+ + \lambda_- 2r -1)}{2} + O(1) & \text{ when }n \text{ is odd.}
\end{align*}
In conclusion, the coefficient of $n$ in \eqref{some expression for vn} is
\[
\widetilde{\lambda} = \frac{1}{2}\left((\lambda_+ - r) + (\lambda_- - r)\right) -\frac{1}{2} = \frac{\lambda_+ + \lambda_- - 2r-1}{2}.
\]
In particular, for $n\gg0$ we obtain
\[
v_n =  \widetilde{\lambda} n  +\widetilde{\mu} p^n + \nu,  
\]
where $\widetilde{\lambda}$, $\widetilde{\mu}$ are as above and the $\nu$ is independent of $n$. 
\end{proof}

\section{Growth in the Non-Cotorsion Case}
We now explore what happens when at least one of the Selmer groups $\Sel_{\pm,\Gr}(\EC/K_\infty)$ is not $\Lambda$-cotorsion.
Mazur's Growth Number Conjecture has been extended to the supersingular setting by A.~Lei--F.~Sprung; see \cite{leisprung}.
Partial progress has been made in this direction by S.~Kleine--A.~Matar--R.~Sujatha; see \cite{KMS_ss}.
But the evidence is limited.
In Section~\ref{both positive rank}, we show that both $\Sel^\vee_{\pm,\Gr}(\EC/K_\infty)$ cannot have positive $\Lambda$-rank.

We first show that $\EC(K)$ always has positive rank.
\begin{lemma}
Fix $\bullet\in \{\pm\}$.
Suppose that $\Sha(\EC/K)[p^\infty]$ is finite.
Then
\[
\rk_{\Z} \EC(K) \geq \rk_{\Lambda} \Sel^\vee_{\bullet, \Gr}(\EC/K_\infty).
\]
In particular, if either signed Selmer dual has positive $\Lambda$-rank, then $\EC(K)$ has positive rank.
\end{lemma}
\begin{proof}
For ease of notation, set $X^\bullet =  \Sel^\vee_{\bullet, \Gr}(\EC/K_\infty)$.
Suppose that it has $\Lambda$-rank $r$.
By Control Theorem~\ref{control} we know
\[
X^\bullet/TX^\bullet \simeq \Sel^\vee_{\bullet, \Gr}(\EC/K) = \Sel^\vee(\EC/K).
\]
For the last equality we use the fact that at level $0$, both signed local conditions at $\p$ are the usual Kummer condition.
Since $\Sha(\EC/K)[p^\infty]$ is assumed to be finite, it is clear that 
\[
\rk_{\Z}\EC(K) = \rk_{\Z_p}\Sel^\vee(\EC/K) = \rk_{\Z_p} (X^{\bullet}/TX^{\bullet}) = \dim_{\Q_p}(X^\bullet/TX^\bullet)_{(T)} = \dim_{\Q_p}(X^\bullet_{(T)}/TX^\bullet_{(T)}).
\]
The ring $\Lambda_{(T)}$ is a discrete valuation ring with uniformizer $T$ and residue field $\Q_p$.
The structure theorem gives
\[
M_{(T)}\simeq\Lambda_{(T)}^{r} \oplus
\text{a torsion module}.
\]
Its quotient modulo $T$ has dimension at least $r$ over $\Q_p$.
This gives the desired inequality.
\end{proof}

Throughout this section we assume that $\Sel_0(\EC/K)=0$ and that $\EC(K_{v})[p]=0$ for all $v\in S$.
This implies the vanishing of $\Sel^\vee_0(\EC/K_\infty)$ and $\EC(K_{\infty,v})[p^\infty]$.
By Poitou--Tate duality, we can conclude that $H^2_{\Iw}(T_{\EC})=0$.
Using \cite[Corollary~8.4.8.2(i)]{nekovavrselmer} and the vanishing of $H^2_{\Iw}(T_{\EC})$, we obtain
\begin{equation}
\label{CD}
H^1_{\Iw}(T_{\EC})/\omega_m H^1_{\Iw}(T_{\EC}) \simeq H^1(G_S(K_m), T_{\EC}).
\end{equation}
Define 
\[
V_m = \begin{cases}
    \Q_p[T]/(\Phi_m(1+T)) & \text{ if } m\geq 1\\
    \Q_p & \text{ if } m=0.
\end{cases}
\]
\begin{lemma}
\label{local mult one}
For every $n\geq 0$, the following isomorphism of $\Q_p[\Gal(K_n/K)]$-modules holds
\[
\EC(K_{n,\p}) \otimes \Q_p \simeq \bigoplus_{m=0}^n V_m.
\]
In particular, each $V_m$ occurs with multiplicity one.
\end{lemma}
\begin{proof}
Since $\p$ is totally ramified in $K_\infty/K$, we can write
\[
\EC(K_{n,\p}) \otimes \Q_p \simeq K_{n,\p} \simeq \Q_p[\Gal(K_n/K)] \simeq \bigoplus_{m=0}^n V_m.
\]
In particular, each $V_m$ occurs with multiplicity one in the local Mordell--Weil representation.    
\end{proof}
\begin{lemma}
\label{glob mult}
Suppose that $H^2_{\Iw}(T_{\EC})=0$.
Then for every $n\geq 0$ and $0\leq m \leq n$, the multiplicity of $V_m$ in $\EC(K_n)\otimes \Q_p$ is at most two.
Moreover, if the multiplicity is two, the rational global Kummer map induces as isomorphism
\[
(\EC(K_n) \otimes\Q_p)_{V_m} \xrightarrow{\sim} (H^1(G_S(K_n), T_{\EC}) \otimes\Q_p)_{V_m}.
\]
\textit{The notation $(M)_{V_m}$ means the $V_m$-constituent of $M$.}
\end{lemma}
\begin{proof}
By Theorem~\ref{H1 Iw free of rank 2} and \eqref{CD} we have
\[
H^1(G_S(K_n), T_{\EC}) \otimes\Q_p \simeq (\Lambda/(\omega_n))^{\oplus 2} \otimes \Q_p \simeq \bigoplus_{m=0}^n V_m^{\oplus 2}.
\]
The global Kummer map is injective. Hence each $V_m$ occurs in the Mordell–Weil representation with multiplicity at most two.
If its multiplicity is two, the Kummer map is an injection between two isotypic components of equal dimension, and is therefore an isomorphism.
\end{proof}
\begin{remark}
If $\dim_{V_m}(\EC(K_n) \otimes \Q_p)_{V_m}>0$ then the localization at $\p$ is surjective on the $V_m$-component.
\end{remark}

Fix $\bullet\in\{\pm\}$ and assume that $\Sel^\vee_{\bullet,\Gr}(\EC/K_\infty)$ is $\Lambda$-torsion, whereas $\Sel^\vee_{-\bullet,\Gr}(\EC/K_\infty)$ has positive $\Lambda$-rank.
Section~\ref{kobayashi rank} treats $\nabla \Sha(\EC/K_n)[p^\infty]^\vee$ at the layers for which $(-1)^n=\bullet$.
We now study the complementary parity, namely $(-1)^{n+1}=\bullet$.

In the previous section, the signed local condition at $\p$ detects the new cyclotomic contribution directly.
At the complementary parity this mechanism is no longer available, since no new $\bullet$-signed cyclotomic factor appears between levels $n-1$ and $n$.
We therefore compare the defect of the full $(\bullet,\Gr)$-localization map with the defect obtained after forgetting the local condition at the ramified prime.
The modules $\cY_n^\bullet$ and $\cZ_n$ introduced below measure these two defects, while their primed analogues replace finite-level global cohomology by Iwasawa cohomology in order to make the transition maps easier to study. 

We will need the following definitions
\[
\mathcal{Y}_n^\bullet =\coker\left(H^1(G_S(K_n),T_{\EC})\to \frac{H^1(K_{n,\p},T_{\EC})}{H^1_\bullet(K_{n,\p},T_{\EC})}\times\frac{H^1(K_{n,\bar{\p}},T_{\EC})}{\EC(K_{n,\bar{\p}})\otimes \Z_p} \right)
\]
The module $\cY_n^\bullet$ measures the defect of surjectivity of the global-to-local map defining the $(\bullet,
\Gr)$-Selmer condition.
Equivalently, $\cY_n^\bullet$ is the local obstruction term that appears in the Poitou--Tate exact sequence when comparing the $(\bullet,\Gr)$-Selmer group with the fine Selmer group.
In fact,
\begin{equation}
\label{dual}
0 \longrightarrow \mathcal{Y}_n^{\bullet} \longrightarrow \Sel^\vee_{\bullet,\Gr}(\EC/K_n) \longrightarrow \Sel^{\vee}_0(\EC/K_n) \longrightarrow 0.
\end{equation}
Further define 
\[
\cZ_n  =\coker\left(H^1(G_S(K_n),T_{\EC})\longrightarrow \frac{H^1(K_{n,\bar{\p}},T_{\EC})}{\EC(K_{n,\bar{\p}})\otimes \Z_p}\right)
\]
The module $\cZ_n$ is obtained by forgetting the local condition at the ramified prime.
By global Tate duality, forgetting the local condition at $\bar{\p}$ we have an exact sequence
\begin{equation}
\label{d}
0 \longrightarrow \cZ_n \longrightarrow \Sel^{\vee}_{0,\Gr}(\EC/K_n) \longrightarrow \Sel_0^{\vee}(\EC/K_n) \longrightarrow 0.
\end{equation}
{By \eqref{CD}, these cokernels can equivalently be computed using $H^1_{\Iw}(T_{\EC})/\omega_n$ in place of $H^1(G_S(K_n),T_E)$.}

Recall the map $\proj: H^1_{\Iw}(T_{\EC}) \to \Lambda$ introduced in Section~\ref{kobayashi rank}.
This was obtained by composing localization at $\bar{\p}$ with the quotient by the Greenberg local condition.
By the local identifications of Section~\ref{unramified Zp ext}, the map defining $\mathcal{Z}_n$ is induced by $\proj$ modulo $\omega_n$.
In other words,
\[
\cZ_n \simeq \coker\left(H^1_{\Iw}(T_{\EC})/\omega_n \xrightarrow{\proj} \Lambda/\omega_n\right).
\]
Further set
\[
\mathcal{A}_\infty = \ker(\proj) \qquad \text{ and } \qquad \mathcal{Z}_\infty = \coker(\proj).
\]
Then $\mathcal{Z}_n = \cZ_\infty/\omega_n \cZ_\infty$.
We also define
\[
\mathcal{A}_n = \ker\left( H^1_{\Iw}(T_{\EC})_{\Gamma_n} \longrightarrow \frac{H^1(K_{n,\bar{\p}},T_{\EC})}{\EC(K_{n,\bar{\p}})\otimes \Z_p}\right) = \ker\left(H^1_{\Iw}(T_{\EC})/\omega_n \longrightarrow \Lambda/\omega_n\right).
\]
{We write the exact sequence
\[
0 \longrightarrow \mathcal{A}_\infty \longrightarrow H^1_{\Iw}(T_{\EC}) \xrightarrow{\proj} \Lambda \longrightarrow \mathcal{Z}_\infty \longrightarrow 0.
\]
Writing $B = \Image(\proj)$, we obtain two short exact sequences
\begin{equation}
\label{eq: first of the short exact sequence}
0 \longrightarrow \mathcal{A}_\infty \longrightarrow H^1_{\Iw}(T_{\EC}) \longrightarrow B \longrightarrow 0.
\end{equation}
and 
\begin{equation}
\label{eq: second of the short exact sequence}
0 \longrightarrow B \longrightarrow \Lambda \longrightarrow \mathcal{Z}_\infty \longrightarrow 0.
\end{equation}
We consider the multiplication by $\omega_n$ and apply snake lemma to \eqref{eq: second of the short exact sequence}, this yields
\[
\mathcal{Z}_\infty[\omega_n] \simeq \ker\left( B/\omega_n B \longrightarrow \Lambda/\omega_n \Lambda\right).
\]
Here we use the fact that since $\Lambda$ is a domain, multiplication by $\omega_n$ is injective on $\Lambda$ and on $B$.
Now we once again consider the multiplication by $\omega_n$ and apply snake lemma to \eqref{eq: first of the short exact sequence} to obtain
\[
0 \longrightarrow \mathcal{A}_\infty/\omega_n \mathcal{A}_\infty \longrightarrow H^1_{\Iw}(T_{\EC})/\omega_n H^1_{\Iw}(T_{\EC}) \longrightarrow B/\omega_n B \longrightarrow 0
\]
Now we note that $\overline{\proj}$ (whose kernel is defined to be $\mathcal{A}_n$) factors as
\[
H^1_{\Iw}(T_{\EC})/\omega_n H^1_{\Iw}(T_{\EC}) \longrightarrow B/\omega_n B \longrightarrow \Lambda/\omega_n \Lambda\
\]
The kernel of the first arrow is $\mathcal{A}_\infty/\omega_n \mathcal{A}_\infty$ and the kernel of the second arrow is $\mathcal{Z}_\infty[\omega_n]$.
This} yields
\begin{equation}
\label{reduction modulo omegan}
0 \longrightarrow \mathcal{A}_\infty/ \omega_n \mathcal{A}_\infty \longrightarrow \mathcal{A}_n \xrightarrow{\delta_n} \mathcal{Z}_{\infty}[\omega_n] \longrightarrow 0.
\end{equation}
The map $\delta_n$ can be defined more explicitly as follows: Take $x\in \mathcal{A}_n$, choose a lift $h\in H^1_{\Iw}(T_{\EC})$.
Then $\proj(h)\in \omega_n \Lambda$ so $\proj(h) = \omega_n a$.
The map $\delta_n$ is then $x \mapsto a + \Image(\proj)$.
As $\Lambda$ does not contain any $\Lambda$-torsion, we note that $a$ is unique.
If we replace $h$ by $h+\omega_n h'$, then $a$ changes to $a+\proj(h')$, so its class in $\mathcal{Z}_\infty$ is unchanged.
We finally define
\[
\cX_n :=\coker\left( \mathcal{A}_n \longrightarrow \frac{H^1(K_{n,\p}, T_{\EC})}{H^1_{\bullet}(K_{n,\p}, T_{\EC})}\right) = \coker\left( \mathcal{A}_n \xrightarrow{\Col_{n}^{\bullet}} \Lambda/(\omega_n^\bullet)\right) = (\Lambda/\omega_n^{\bullet})/\Col_{n}^\bullet(\mathcal{A}_n) = \frac{\Lambda}{\Col^\bullet(\mathcal{A}_n) + (\omega_n^\bullet)}.
\]



Define
\[
W^{0}_n = \Sel_{0,\Gr}(\EC/K_n)\cap (\EC(K_n)\otimes \Q_p/\Z_p).
\]
Set $W^0_\infty = \varinjlim_{n} W^0_n$.
For a class $\EC(K_n) \otimes \Q_p/\Z_p$, the Greenberg condition at $\bar{\p}$ and the usual conditions away from $p$ hold automatically, by compatibility of global and local Kummer maps.
Thus such a class belongs to $\Sel_{0,\Gr}$ precisely when its localization at $\mathfrak p$ is zero.
Therefore the definition implies
\begin{equation}
\label{psin defi}
W_n^0 = \ker\left( \EC(K_n) \otimes \Q_p/\Z_p \xrightarrow{\psi_n} \EC(K_{n,\p}) \otimes \Q_p/\Z_p\right).
\end{equation}
Upon restricting the usual Selmer--Sha quotient map to $\Sel_{0,\Gr}(\EC/K_n)$, its kernel is exactly $W_n^0$.
Hence
\[
\Sel_{0,\Gr}(\EC/K_n)/W_n^0
\hookrightarrow\Sha(\EC/K_n)[p^\infty].
\]
Finiteness of the latter gives
\begin{equation}
\label{Sel0Gr and Wn0 comparison after tensoring with Qp}
\Sel^\vee_{0,\Gr}(\EC/K_n) \otimes \Q_p
\simeq (W_n^0)^\vee\otimes\Q_p.
\end{equation}

\begin{lemma}
\label{this was a nightmare}
Suppose that $\Sel_0(\EC/K)=0$, $\EC(K_v)[p]=0$ for all $v\in S$, and that $(-1)^{n+1} = \bullet$.
Then $\cX_n \simeq \cX_{n-1}$.
\end{lemma}

\begin{proof}
Set $\cX_\infty = \coker(\mathcal{A}_\infty \xrightarrow{\Col^\bullet} \Lambda)$.
The Coleman map induces $\mathcal{A}_n \to \Lambda/(\omega_n^\bullet)$ and the image of $\mathcal{A}_\infty/\omega_n \mathcal{A}_\infty$ is killed in
\[
\cX_\infty/\omega_n^\bullet\cX_\infty = \frac{\Lambda}{\Col^{\bullet}(\mathcal{A}_\infty) + (\omega_n^\bullet)} \simeq \frac{(\Lambda/(\omega_n^\bullet))}{\Image(\mathcal{A}_{\infty} \xrightarrow{\Col^\bullet} \Lambda/(\omega_n^\bullet))}.
\]
This map factors through the quotient in \eqref{reduction modulo omegan} and we get a homomorphism $\rho_n: \mathcal{Z}_{\infty}[\omega_{n}] \to \cX_\infty/\omega^{\bullet}_{n}\cX_\infty$.
To see this, consider the map 
\[
f_n:  \mathcal{A}_n \xrightarrow{\Col_{n}^\bullet} \Lambda/(\omega_n^\bullet) \to \cX_\infty/\omega_n^\bullet\cX_\infty.
\]
A representative $a\in \mathcal{A}_\infty$ maps to 0 under $f_n$.
So $f_n(\ker \delta_n)=0$.
But, $\delta_n$ is surjective so we have $\rho_n$ such that $f_n = \rho_n \circ \delta_n$.
{In particular, $\Image(\rho_n) = \Image(\rho_n \circ \delta_n)$.
Since $\rho_n$ is induced by the Coleman map on $\mathcal{A}_n$, its image in $\cX_\infty/\omega_n^\bullet\cX_\infty$ consists precisely of the Coleman images of elements of $\mathcal{A}_n$, taken modulo the Coleman images of $\mathcal{A}_\infty$.
Moreover, the natural inclusion $\mathcal{A}_\infty/\omega_n\mathcal{A}_\infty \hookrightarrow \mathcal{A}_n$ gives $\Col^\bullet(\mathcal{A}_\infty) \bmod\omega_n^\bullet \subseteq
\Col_{n}^\bullet(\mathcal{A}_n) \bmod\omega_n^\bullet$.
Therefore, by the second isomorphism theorem}
\begin{equation}
\label{image of rho n}
\Image(\rho_n) = \Image(\mathcal{A}_n \to \cX_\infty/\omega^{\bullet}_{n}\cX_\infty) = \frac{\Image(\mathcal{A}_n \xrightarrow{\Col_{n}^\bullet} \Lambda/(\omega_n^\bullet))}{\Image(\mathcal{A}_{\infty} \xrightarrow{\Col^\bullet} \Lambda/(\omega_n^\bullet))}.
\end{equation}
{Now, quotienting the target of $\rho_n$ by the image, using} the third isomorphism theorem, and the definition of $\cX_n$, we {see that $\coker(\rho_n) = \cX_n$.}
In particular, we have the short exact sequence
\begin{equation}
\label{rhon and cokernel}
\mathcal{Z}_{\infty}[\omega_{n}] \xrightarrow{\rho_n} \cX_\infty/\omega^{\bullet}_{n}\cX_\infty \longrightarrow \cX_n \longrightarrow 0.
\end{equation}
Since $\mathcal{Z}_\infty$ is a quotient of $\Lambda$, it is Noetherian; there exists $n_0$ such that $\mathcal{Z}_{\infty}[\omega_{n}]$ stabilizes for $n\geq n_0$.

\medskip

\noindent \textit{Claim 1:} $\Image(\rho_{n_0})$ is finite.

\medskip

\noindent \textit{Justification:}
It suffices to show that $\Image(\rho_{n_0}) \otimes \Q_p=0$.
The map $\rho_{n_0}$ is $\Lambda$-linear.
After tensoring with $\Q_p$, 
we use the semi-simplicity of $\Q_p[\Gal(K_{n_0}/K)]$ and argue separately on the irreducible components $V_m = \Q_p/\Phi_m(1+T)$ where $\Phi_0(1+T)=T$.

The target of $\rho_{n_0}$ is annihilated by $\omega_{n_0}^{\bullet}$, 
so we only need to check those $m$ for which $\Phi_m(1+T) \mid \omega_{n_0}^{\bullet}$.
Fix such an $m$.
Suppose that the $V_m$-constituent of $\mathcal{Z}_{\infty}[\omega_{n_0}] \otimes \Q_p$ is non-zero.
By definition, this means $\Image(\proj) \subseteq (\Phi_m(1+T))$.

Now using the definition of $\mathcal{Z}_{n_0}$ in \eqref{d} and the vanishing of the fine Selmer group, we obtain
\[
H^1(G_S(K_{n_0}), T_{\EC}) \longrightarrow \frac{H^1(K_{{n_0}, \bar{\p}}, T_{\EC})}{\EC(K_{n, \bar{\p}}) \otimes \Z_p} \longrightarrow \Sel^\vee_{0,\Gr}(\EC/K_{n_0}) \longrightarrow 0.
\]
Via the identifications in Proposition~\ref{pro:control} and \eqref{CD} we get
\[
H^1_{\Iw}(T_{\EC})/\omega_{n_0} H^1_{\Iw}(T_{\EC}) \xrightarrow{\proj} \Lambda/\omega_{n_0} \longrightarrow \Sel^\vee_{0,\Gr}(\EC/K_{n_0}) \longrightarrow 0.
\]
Since $\Image(\proj)\subseteq(\Phi_m(1+T))$, the map induced by $\proj$ on the $V_m$-constituent is zero.
Tensoring the preceding exact sequence with $\Q_p$ and taking its $V_m$-constituent therefore gives
\[
V_m^{\oplus 2} \xrightarrow{\; 0 \; } V_m \longrightarrow V_m \longrightarrow 0.
\]
In other words, the $V_m$-constituent of $\Sel^\vee_{0,\Gr}(\EC/K_{n_0})  \otimes \Q_p$ is $V_m$ (i.e., dimension 1). 
Via \eqref{Sel0Gr and Wn0 comparison after tensoring with Qp}, this is equal to the multiplicity of $V_m$ in $\ker(\widetilde{\psi}_{n_0}: \EC(K_{n_0})\otimes \Q_p \to \EC(K_{{n_0},\p})\otimes \Q_p)$.
The restriction of $\widetilde{\psi}_{n_0}$ to $V_m$ is non-zero. 
Recall that $V_m$ is irreducible over $\Q_p$ and occurs with multiplicity one (see Lemma~\ref{local mult one}). 
By Lemma~\ref{glob mult} we know that $(\EC(K_{n_0}) \otimes \Q_p)_{V_m} \simeq V_m^{\oplus 2}$.
 and that the $V_m$-component of $H^1(G_S(K_{n_0}),T_{\EC})
\otimes\Q_p$ has multiplicity two.
In particular, there is an isomorphism on this component. 
Every global compact cohomology class in this $V_m$-component is therefore a rational linear combination of global Kummer classes.

The global and local Kummer maps commute with localization.
It follows that every global compact cohomology class in this component localizes at $\p$ into the image of the rational local Kummer subgroup
\[
\EC(K_{n_0,\p})\otimes\Q_p \subset H^1(K_{n_0,\p},T_{\EC}) \otimes\Q_p.
\]
Localization respects the $\Gal(K_{n_0}/K)$-action, so these classes lie in the $V_m$-component of the local Kummer subspace.

We previously defined $H^1_{\bullet}(K_{n_0,\p},T_{\EC})$ to be 
the exact annihilator of $\widehat{\EC}^{\bullet}(K_{n_0,\p})\otimes \Q_p/\Z_p$ under the local Tate pairing. 
By local Tate duality, the usual local Kummer subgroup $\EC(K_{n_0,\p})\otimes\Z_p$ is the exact annihilator of $\EC(K_{n_0,\p})\otimes\Q_p/\Z_p$.
Since $\widehat{\EC}^{\bullet}(K_{n_0,\p}) \subseteq \EC(K_{n_0,\p})$, taking annihilators reverses the inclusion and gives
\[
\EC(K_{n_0,\p})\otimes\Z_p  \subset H^1_{\bullet}(K_{n_0,\p},T_{\EC})= \ker(\Col^\bullet_{n_0}). 
\]
By local Tate duality, $\Col_{n_0}^{\bullet}$ annihilates the rational local Kummer subspace.
Since every global cohomology class in the $V_m$-component is a rational Kummer class, compatibility of the global and local Kummer maps with localization shows that $\Col_{n_0}^{\bullet}$ vanishes on the localization of this component.
In short, the composite
\[
\left(H^1(G_S(K_{n_0}),T_{\EC})
\otimes\Q_p\right)_{V_m} \xrightarrow{\loc_{\p}} H^1(K_{n_0,\p},T_{\EC}) \otimes \Q_p \xrightarrow{\Col^\bullet_{n_0}} (\Lambda/\omega^\bullet_{n_0}) \otimes \Q_p
\]
is zero.
Since $\Phi_m(1+T) \mid \omega^\bullet_{n_0}$, we conclude $\Col^{\bullet}(H^1_{\Iw}(T_{\EC})) \subseteq (\Phi_m(1+T))$.

Finally, $\rho_{n_0}(z)$ is represented by the signed Coleman image of a lift of $z$ to $\mathcal A_{n_0}$.
The previous inclusion shows that the $V_m$-constituent is zero.
This applies to every constituent that could contribute to the rational image.
This proves the claim.

In what follows, we use the stabilization of $\cZ_{\infty}[\omega_n] = \cZ_{\infty}[\omega_{n_0}]$ for all $n\geq n_0$.

\medskip

\noindent \textit{Claim 2:}
Set $k_n = \#\{j \ : \ n_0 < j \leq n ; (-1)^j = -\bullet\}$.
For every $n\geq n_0$, write $\iota_n : \cX_\infty/\omega_{n_0}^\bullet\cX_\infty \to \cX_\infty/\omega_n^\bullet\cX_\infty$ be the map induced by multiplication by $\omega_n^\bullet/\omega^\bullet_{n_0}$.
Then for every $z\in \cZ_{\infty}[\omega_{n_0}]$,
\[
\rho_n(z) = p^{k_n} \iota_n(\rho_{n_0}(z)).
\]

\noindent \textit{Justification:}
Fix $z\in \cZ_{\infty}[\omega_{n_0}]$.
Choose a lift $\tilde{z}\in \Lambda$.
Since $\omega_{n_0}z=0$, there is an $h\in H^1_{\Iw}(T_{\EC})$ such that 
\[
\proj(h) = \omega_{n_0}\tilde{z}.
\]
The image of $h$ modulo $\omega_{n_0}$ belongs to $\mathcal A_{n_0}$, and $\delta_{n_0}(h \mod \omega_{n_0})=z$. 
Thus $\rho_{n_0}(z)$ is represented by $\operatorname{Col}^\bullet(h)$ modulo $\operatorname{Col}^\bullet(\mathcal A_\infty)+(\omega_{n_0}^\bullet)$.
For $n\geq n_0$, set
\[
h_n = \frac{\omega_n}{\omega_{n_0}}h.
\]
Then $\proj(h_n) = \omega_n \tilde{z}$.
Thus, $h_n$ defines an element of $\mathcal{A}_n$ and $\delta_n(h_n\mod \omega_n)=z$.
Furthermore, $\rho_n(z)$ is represented by
$\Col^\bullet(h_n) = \omega_n/\omega_{n_0} \Col^\bullet(h)$.

By definition write
\begin{equation}
\label{need to substitute}
\frac{\omega_n}{\omega_{n_0}} = \frac{\omega^\bullet_n}{\omega^{\bullet}_{n_0}} \prod_{\substack{ n_0 < j \leq n \\ (-1)^j = -\bullet }}\Phi_{j}(1+T).
\end{equation}
Since for all $j> n_0$, we have $\Phi_j(1+T) \equiv p \pmod{\omega_{n_0}}$, it follows that 
\[
\prod_{\substack{ n_0 < j \leq n \\ (-1)^j = -\bullet }}\Phi_{j}(1+T) \equiv p^{k_n} \pmod{\omega^\bullet_{n_0}}. 
\]
\eqref{need to substitute} becomes
\[
\frac{\omega_n}{\omega_{n_0}} = p^{k_n}\frac{\omega^\bullet_n}{\omega^{\bullet}_{n_0}} \pmod{\omega^{\bullet}_{n_0}}.
\]
In $\cX_\infty/\omega_n^\bullet\cX_\infty$, we have
\begin{align*}
    \rho_n(z) & = \frac{\omega_n}{\omega_{n_0}} \Col^\bullet(h) \mod \omega_n^\bullet\cX_\infty\\
    & = \frac{\omega^\bullet_n}{\omega^{\bullet}_{n_0}}\prod_{\substack{ n_0 < j \leq n \\ (-1)^j = -\bullet }}\Phi_{j}(1+T) \Col^\bullet(h)\mod \omega_n^\bullet\cX_\infty\\
    &=\frac{\omega^\bullet_n}{\omega^{\bullet}_{n_0}}\left(\prod_{\substack{ n_0 < j \leq n \\ (-1)^j = -\bullet }}\Phi_{j}(1+T) \Col^\bullet(h)\mod \omega^\bullet_{n_0}\cX_\infty\right)\mod \omega_n^\bullet\cX_\infty\\
     &=\frac{\omega^\bullet_n}{\omega^{\bullet}_{n_0}}(p^{k_n}\Col^\bullet(h)\mod \omega_{n_0}\cX_\infty) \mod \omega_n^\bullet\cX_\infty.\\
    & = p^{k_n} \iota_n (\rho_{n_0}(z)).
\end{align*}
This proves the claim.

We now complete the proof of the lemma.
By Claim 1, the image of $\rho_{n_0}$ is finite.
So, there exists $c\geq 0$ such that $p^c \Image(\rho_{n_0})=0$.
As $k_n \to \infty$, Claim 2 implies that $\rho_n =0$ for $n\gg 0$.
From \eqref{rhon and cokernel}, we have 
\[
\cX_n \simeq \frac{\cX_{\infty}}{\omega_n^\bullet \cX_{\infty}}.
\]
Since $\omega_n^\bullet=\omega_{n-1}^\bullet$ when $(-1)^{n+1}=\bullet$, the natural transition $\cX_n\to\cX_{n-1}$ is an isomorphism.
\end{proof}

The next result compares $\cY_n^\bullet$ and $\cZ_n$ at the level of Kobayashi ranks, and we see that for $n\gg0$ the difference is a constant.

\begin{proposition}
\label{lemma 7.2}
Suppose that $\Sel_0(\EC/K)=0$ and $\EC(K_v)[p]=0$ for all $v\in S$.
Suppose that $(-1)^{n+1}=\bullet$, and assume that the natural transition map $\pi_n^{\cY}: \cY_n^\bullet \longrightarrow \cY_{n-1}^\bullet$ has finite kernel\footnote{This is true for all $n$ large enough because $\cY_n^{\bullet}$ is torsion.}.
{Let $r_\bullet$ be the rank of $\mathcal{Y}^{\bullet}_n $ and $r'$ be the rank of $\cZ_n$ when $n\gg 0$.
Then 
\[
\nabla \mathcal{Y}_n^\bullet = \nabla \cZ_n + r^\bullet - r'.
\]
}
\end{proposition}

\begin{proof}
We begin with a crucial observation.
Since $(-1)^{n+1}=\bullet$, no new $\bullet$-signed cyclotomic factor appears between levels $n-1$ and $n$.
Hence $\omega_n^\bullet=\omega_{n-1}^\bullet$.
Also the natural transition induces an isomorphism
\[
\frac{H^1(K_{n,\p}, T_{\EC})}{H^1_{\bullet}(K_{n,\p}, T_{\EC})} \simeq \frac{H^1(K_{{n-1},\p}, T_{\EC})}{H^1_{\bullet}(K_{{n-1},\p}, T_{\EC})}.
\]
We have the following short exact sequence for $m=n, n-1$
\[
0\longrightarrow \cX_m \longrightarrow \cY_m^\bullet \longrightarrow \cZ_m \longrightarrow0.
\]
This yields a commutative diagram
\[
\begin{tikzcd}0\arrow[r]&\cX_n\arrow[r]\arrow[d,"\pi_n^{\mathcal{X}}"]&\mathcal{Y}^\bullet_n \arrow[r,"q_n"]\arrow[d,"\pi_n^{\cY}"] &\cZ_n\arrow[r]\arrow[d,"\pi_n^{\mathcal{Z}}"]& 0\\
0\arrow[r]&\cX_{n-1}\arrow[r]& \mathcal{Y}^\bullet_{n-1} \arrow[r,"q_{n-1}"] &\cZ_{n-1}\arrow[r]& 0\end{tikzcd}
\]

By Lemma~\ref{this was a nightmare}, we know that $\pi_n^{\cX}$ is an isomorphism for $n\gg0$ such that $(-1)^n = -\bullet$.
By the snake lemma, $\ker\pi_n^{\mathcal{Y}} \simeq \ker\pi_n^{\cZ}$.
In particular, if $\ker \pi_n^{\cY}$ is finite, then so is $\ker \pi_n^{\cZ}$.
Also,
\[
\operatorname{length}_{\Z_p}\ker \pi_n^{\cY} =  \operatorname{length}_{\Z_p} \ker \pi_n^{\cZ}.
\]
Since both transition maps are surjective, the definition of Kobayashi rank gives
\begin{align*}
\nabla \mathcal{Y}^\bullet_n -\rk_{\Z_p} \mathcal{Y}^\bullet_{n-1}  & =\length_{\Z_p} \ker\pi_n^{\mathcal{Y}} \\
\nabla \cZ_n-\rk_{\Z_p} \cZ_{n-1} & =\length_{\Z_p} \ker\pi_n^{\cZ}.
\end{align*}
The result follows because these ranks are eventually constant, with respective values $r_\bullet$ and $r'$. 
\end{proof}



We now return from the local obstruction terms to the Tate--Shafarevich group.

\begin{proposition}
\label{prop 7.4}
Suppose that $\Sel_0(\EC/K)=0$ and $\EC(K_v)[p]=0$ for all $v\in S$.
Let $(-1)^{n+1}=\bullet$.
Then
\[
\nabla \Sha(\EC/K_n)[p^\infty]^\vee=\nabla \cZ_n+r^\bullet-r'-\nabla (W_n^{\bullet})^\vee,
\]
where $W_n^{\bullet} = \Sel_{\bullet,\Gr}(\EC/K_n)\cap (\EC(K_n)\otimes \Q_p/\Z_p)$.
\end{proposition}

\begin{proof}
{Since $\Sel^\vee_{-\bullet,\Gr}(\EC/K_\infty)$ has positive $\Lambda$-rank, it follows from Lemma~\ref{rank-nonysense} that
\[
\rk \EC(K_n) - \rk \EC(K_{n-1}) = \phi(p^n).
\]
The new Mordell--Weil quotient $\EC(K_n)/\EC(K_{n-1]})\otimes \Q_p$ is one copy of $\Q_p[T]/\langle \Phi_n(T+1)\rangle$.}
Consider the localization map
\[
\psi_n\colon\EC(K_n)\otimes \Q_p/\Z_p\longrightarrow \EC(K_{n,\p})\otimes \Q_p/\Z_p.
\]

\medskip

\noindent {\textit{Claim:} $\Image(\psi_n) + \widehat{\EC}^{\bullet}(K_{n,\p}) \otimes \Q_p/\Z_p = \EC(K_{n,\p}) \otimes \Q_p/\Z_p$.}

\smallskip

\noindent {\textit{Justification:}
If the new $\Phi_n$ component of $\EC(K_n)\otimes \Q_p/\Z_p$ localized trivially modulo $\widehat{\EC}^{\bullet}(K_{n,\p}) \otimes \Q_p/\Z_p$, then it would contribute a new $\Phi_n$ component to $\Sel_{\bullet, \Gr}(\EC/K_n)$.
But this latter object is $\Lambda$-cotorsion, so this can happen for only finitely many $n$.
When $n\gg 0$, the new Mordell--Weil component surjects onto the complementary $(-\bullet)$ local component.}

\medskip 
We have the localization map $\loc_{\p,n}: \Sel(\EC/K_n)\to \EC(K_{n,\p}) \otimes \Q_p/\Z_p$ where we identify the local Selmer condition with the image of the local Kummer map.
In particular, if $y\in \EC(K_n)\otimes \Q_p/\Z_p$, then this localization is $\psi_n(y)$.
By the previous claim,
for every element $x\in \Sel(\EC/K_n)$ we can find an element $y\in \EC(K_n)\otimes \Q_p/\Z_p$ such that $\loc_{\p ,n}(x)-\psi
_n(y)\in \widehat{\EC}^\bullet(K_{n,\p})\otimes \Q_p/\Z_p$. Thus, $x-y\in \Sel_{\bullet,\Gr}(\EC/K_n)$.
It follows that 
\[
\Sel(\EC/K_n) = \Sel_{\bullet, \Gr}(\EC/K_n) + \EC(K_n) \otimes \Q_p/\Z_p.
\]
Consequently,
\[
\Sha(\EC/K_n)[p^\infty]=\Sel_{\bullet,\Gr}(\EC/K_n)/W_n^{\bullet}.
\]
Taking Pontryagin duals and Kobayashi ranks yields
\[
\nabla \Sha(\EC/K_n)[p^\infty]^\vee = \nabla \Sel_{\bullet,\Gr}^\vee(\EC/K_n )- \nabla (W_n^{\bullet})^\vee.\]
By \eqref{dual}, we obtain
\[
\nabla \Sel^{\vee}_{\bullet,\Gr}(\EC/K_n)=\nabla \mathcal{Y}^{\bullet}_n+\nabla \Sel^{\vee}_0(\EC/K_n).
\]
Finally combining this with Proposition~\ref{lemma 7.2} and the vanishing of $\Sel_0(\EC/K_n)$ yields
\begin{align*}
    \nabla \Sha(\EC/K_n)[p^\infty]^\vee &=\nabla \mathcal{Y}^{\bullet}_n+\nabla \Sel_0^{\vee}(\EC/K_n) -\nabla (W_n^{\bullet})^\vee\\
    &=\nabla \cZ_n+r_\bullet-r' -\nabla (W_n^{\bullet})^\vee. \qedhere
\end{align*}
\end{proof}

The above proposition reduces the computation of $\nabla \Sha(\EC/K_n)[p^\infty]^\vee$ to understanding $\cZ_n$ and  $W_n^\bullet$.
The term $\cZ_n$ is accessible through the exact sequence \eqref{d}, which relates it to $\Sel_{0,\Gr}(\EC/K_n)$ and the fine Selmer group.
In what follows we study the Mordell--Weil contribution inside $\Sel_{0,\Gr}(\EC/K_n)$ and then compare its growth with that of $W_n^\bullet$.

\begin{theorem}
\label{control for Sel0Gr}
The dual Selmer group $\Sel^\vee_{0,\Gr}(\EC/K_\infty)$ is $\Lambda$-torsion.
Moreover, the natural restriction map
\[
\Sel_{0,\Gr}(\EC/K_n) \longrightarrow \Sel_{0,\Gr}(\EC/K_\infty)^{\Gamma_n}
\]
has uniformly bounded kernel and cokernel for all $n$.
\end{theorem}

\begin{proof}
The cotorsionness follows from the observation that
$\Sel_{0,\Gr}(\EC/K_n)\subset \Sel_{\bullet,\Gr}(\EC/K_n)$.
The control theorem follows by a usual argument by studying the restriction diagram.
The global restriction is controlled by inflation-restriction and similarly for the local map at $\p$.
The local map at $\bar{\p}$ is an isomorphism by Lemma~\ref{isomorphis-ordinary}.
At the other primes, the kernel and cokernel can be shown to be finite by the usual argument.
\end{proof}

\begin{lemma}
\label{lemma 7.6}
Let $\lambda_{0,\Gr}$, $\mu_{0,\Gr}$ be the Iwasawa invariants of $\Sel_{0,\Gr}(\EC(K_\infty)$ and $\lambda_0$, $\mu_0$ be the Iwasawa invariants of $\Sel_{0}(\EC(K_\infty)$.
Then 
\[
\nabla \cZ_n=(\lambda_{0,\Gr}-\lambda_0) + \phi(p^n)(\mu_{0,\Gr}-\mu_0).
\]
\end{lemma}

\begin{proof}
By \eqref{d} we know that 
\[
\nabla \cZ_n = \nabla \Sel_{0,\Gr}^\vee(\EC/K_n) - \nabla \Sel_{0}^\vee(\EC/K_n). 
\]
The control theorems for $\Sel_0(\EC/K_n)$ and $\Sel_{0,\Gr}(\EC/K_n)$ now yields the result.
\end{proof}

The Iwasawa invariants of $(W_{\infty}^0)^\vee$ are denoted by $\lambda_{0,\Gr}^W$ and $\mu_{0,\Gr}^W$.
In the next two lemmas we compare the finite-level Mordell--Weil intersections with the corresponding infinite-level object.

\begin{lemma}
\label{global to local point} Let $n_0$ be minimal such that $e_n\le 1$ for all $n\ge n_0$. 
Assume that for every $m\geq n\ge n_0$, there is a unique prime above $\bar{\p}$ in $K_m$.
Let $P\in E(K_m)$.
Then
\[
P \in \EC(K_n) \Longleftrightarrow \loc_{\bar{\p}}(P)\in \EC(K_{n,\bar{\p}}).
\]
\end{lemma}

\begin{proof}
The forward implication is immediate.

Assume now that $P\notin \EC(K_n)$.
Note that 
\[
\EC(K_m)\otimes \Q_p=(\EC(K_n)\otimes \Q_p) \oplus \bigoplus_{n<k\le m}(\Q_p[T]/\Phi_k(T+1))^{e_k}.
\]
Likewise $\EC(K_{m,\bar{\p}})\otimes \Q_p = \EC(K_{n,\bar{\p}})\otimes \Q_p \oplus \bigoplus_{n<k\le m} \Q_p[T]/\Phi_k(T+1)$.
As $e_n\le 1$ for all $k\ge n$ it follows that 
\[
\loc_{\bar{\p}} \colon \EC(K_m)\otimes \Q_p\to \EC(K_{m,\bar{\p}})\otimes \Q_p\]
is injective on $\bigoplus_{n<k\le m}\Q_p[T]/\Phi_k(T+1))^{e_k}$.
As $P\notin \EC(K_n)$ its image in $\EC(K_m)\otimes \Q_p$ is of the form $(a,b)$ with $a\in \EC(K_n)\otimes \Q_p$ and $0\neq b\in \oplus_{n<k\le m}\Q_p[T]/\Phi_k(T+1))^{e_k}$. It follows that $\loc_{\bar{\p}}(P)\notin \EC(K_{n,\bar{\p}})\otimes \Q_p$.
\end{proof}

\begin{lemma}
\label{lemma 7.7}
Assume that $\Sel_0(\EC/K)=0$ and that $\EC(K_v)[p]=0$ for all $v\in S$.
Then for $n\gg 0$,
\[
\nabla (W_n^0)^\vee = \lambda^W_{0,\Gr} + \phi(p^n)\mu^W_{0,\Gr}.
\]
\end{lemma}

\begin{proof}
{We first compare $W_n^0$ with $W_\infty^0[\omega_n]$.
Under the hypothesis $\EC(K_v)[p]=0$ for every $v\in S$, we note that $\Sel_0(\EC/K) \simeq \Sel_0(\EC/K_\infty)^{\Gamma}$.
It follows that $\Sel_0(\EC/K_\infty)=0$.
Consequently, $\Sel_0(\EC/K_n)=0$ for all $n$.}

\medskip

\noindent \textit{Claim:}
The following natural map is injective
\[
\frac{\Sel_{0,\Gr}(\EC/K_n)}{W_n^0} \longrightarrow \frac{\Sel_{0,\Gr}(\EC/K_\infty)}{W_\infty^0}.
\]
In particular, the kernel of the map given by $(\Sel_{0,\Gr}(\EC/K_n) \cap W_\infty^0)/W_n^0$ is trivial.

\smallskip

\noindent \textit{Justification:}
Consider the intersection $P\otimes p^{-l}\in\EC(K_\infty)\otimes\Q_p/\Z_p\cap \Sel_{0,\Gr}(\EC/K_n)$.
Assume that $\omega_n P\neq 0$, i.e. $P\notin\EC(K_n)$.
Then $\loc_{\bar{\p}}(P)\in \EC(K_{\infty,\bar{\p}})\setminus \EC(K_{n,\bar{\p}})$ by Lemma~\ref{global to local point}.
Let $m$ be minimal such that $P\in \EC(K_m)$.
We write $P=P_1+p^kP_2$ where $P_1\in \EC(K_n)$ and $P_2\in \EC(K_m)\setminus \EC(K_n)$.
We choose $k$ maximal among all possible choices.
Note that $P_2$ has a non trivial image in the $\Q_p[T]/\Phi_l(T+1)$ component of $\EC(K_m)\otimes \Q_p$ for some $m\ge l>n$.
In particular $\loc_v(P_2)$ has a non trivial image in $\Q_p[T]/\Phi_l(T+1)$ in $\EC(K_{m,v})\otimes \Q_p$ for $v\in \{\p,\bar{\p}\}$.
As $P \otimes p^{-l}\in \Sel_{0,\Gr}(K_n)$ it follows that $\loc_v(p^kP_2\otimes p^{-l})\in \EC(K_{n,v})\otimes \Q_p/\Z_p$ for $v\in \{\p,\bar{\p}\}$.
This is only possible if $\loc_v(p^kP_2\otimes p^{-l})=0$ by Lemmas~\ref{decomposition} and \ref{isomorphis-ordinary}.
As $\Sel_0(\EC/K_\infty)=0$ this implies that $p^kP_2\otimes p^{-l}=0$.
In particular, $P\otimes p^{-l}=P_1\otimes p^{-l}\in \EC(K_n)\otimes\Q_p/\Z_p$.
This proves the claim.

We have the following diagram
\[
\begin{tikzcd}
    0\arrow[r]&W_n^0\arrow[d]\arrow[r]& \Sel_{0,\Gr}(\EC/K_n)\arrow[r]\arrow[d]& \frac{\Sel_{0,\Gr}(\EC/K_n)}{W_n^0}\arrow[r]\arrow[d]&0\\
    0\arrow[r]&W_\infty^0[\omega_n]\arrow[r]& \Sel_{0,\Gr}(\EC/K_\infty)[\omega_n]\arrow[r]& \frac{\Sel_{0,\Gr}(\EC/K_\infty)}{W_\infty^0}
\end{tikzcd}
\]
We have seen that the right vertical map is injective. The middle one has uniformly bounded kernel and cokernel by Theorem \ref{control for Sel0Gr}. Thus, the same is true for the left vertical map. In particular 
\[
W^0_n \longrightarrow W^0_{\infty}[\omega_n]
\]
has uniformly bounded kernel and cokernel.
The result now follows from the usual Kobayashi rank computation for torsion $\Lambda$-modules.
\end{proof}

We are now in a position to compare $W_n^0$ with $W_n^\bullet$.
At the complementary parity, the new $\Phi_n(T+1)$-component satisfies the opposite signed local condition.
Thus the difference between $W_n^\bullet$ and $W_{n-1}^\bullet$ is measured by the new part of $W_n^0$.
Thus, we see that the Kobayashi rank of $(W_n^\bullet)^\vee$ can be expressed in terms of Iwasawa invariants of $(W_\infty^0)^\vee$, up to a rank correction that we obtained in Proposition~\ref{lemma 7.2}.

\begin{proposition}
\label{prop 7.8}
Assume that $\Sel_0(\EC/K)=0$ and that $\EC(K_v)[p]=0$ for all $v\in S$. 
Then for all $n\gg 0$,
\[
\nabla (W_n^{\bullet})^\vee = \lambda_{0,\Gr}^W + \phi(p^n)\mu_{0,\Gr}^W - r' + r_\bullet.
\]
\end{proposition}

\begin{proof}
Let $P\otimes p^{-l}\in \EC(K_n)\otimes \Q_p/\Z_p$.
Using the decomposition of the Mordell–Weil representation into the old part and the new $\Phi_n(T+1)$-part, write
\[
P\otimes p^{-l} = P_1\otimes p^{-l_1} + P_2\otimes p^{-l_2}
\]
where $P_1\in \EC(K_{n-1})$ and $P_2$ has a non trivial image in the $\Q_p[T]/\Phi_n(T+1)$ component of $\EC(K_n)\otimes \Q_p$. 
Since $(-1)^{n} = -\bullet$, the new constituent satisfies the $-\bullet$ local condition.
The new $\Phi_n(T+1)$-constituent of the local Mordell--Weil group at $\mathfrak p$ is contained in $\widehat{\EC}^{-\bullet}(K_{n,\mathfrak p})\otimes \Q_p/\Z_p$.
It follows that $P_2\otimes p^{-l_2}\in\Sel_{-\bullet,\Gr}(\EC/K_n)$.

Now suppose $P\otimes p^{-l}\in W_n^{\bullet}$.
The new $\Phi_n$-component of the localization of $P_2$ at $\p$ must vanish, because the $\bullet$-signed local subgroup contains no new $\Phi_n$-constituent at this parity.
Hence
\[
P_2 \otimes p^{-l_2}\in W_n^0.
\]
Thus,
\[
W_n^{\bullet} = W_{n-1}^{\bullet} + W_n^0.
\]
Note that
\[
W_{n-1}^{\bullet} \cap W_n^0 = W_{n-1}^0.
\]
Now it follows that
\[
\frac{W_{n}^{\bullet}}{W_{n-1}^{\bullet}} \simeq \frac{W_{n}^0}{W_{n-1}^0}.
\]
Since the inclusions $W_{n-1}^\bullet\subset W_n^\bullet $ dualize to surjections, we have
\[
\nabla (W_n^{\bullet})^\vee = \operatorname{length} \left( \frac{W_n^\bullet}{W_{n-1}^\bullet}\right) + \rk_{\Z_p} (W_{n-1}^{\bullet})^\vee.
\]
Similarly, we also obtain
\[
\nabla (W^0_n)^\vee = \operatorname{length} \left( \frac{W^0_n}{W^0_{n-1}}\right) + \rk_{\Z_p} (W^0_{n-1})^\vee.
\]
Comparing the above two equations and using Lemma~\ref{lemma 7.7} as well as equations \eqref{d} and \eqref{dual},
we obtain
\[
\nabla (W_n^{\bullet})^\vee = \lambda_{0,\Gr}^W + \phi(p^n)\mu_{0,\Gr}^W - r' + r_\bullet.   \qedhere
\]
\end{proof}

Putting everything together we obtain

\begin{theorem}
\label{main thm sec 7.1}
Assume that $\Sel_0(\EC/K)=0$ and that $\EC(K_v)[p]=0$ for all $v\in S$.
Let $n\gg0$ satisfy $(-1)^{n+1} = \bullet$.
Then
\[
\nabla \Sha(\EC/K_n)[p^\infty]^\vee = \lambda_{0,\Gr} -\lambda_{0,\Gr}^W + (\mu_{\Gr,0}-\mu_{\Gr,0}^W) \phi(p^n).
\]
\end{theorem}

\begin{proof}
Recall from Proposition~\ref{prop 7.4} that
\[
\nabla \Sha(\EC/K_n)[p^\infty]^\vee=\nabla \cZ_n+r^\bullet-r'-\nabla (W_n^{\bullet})^\vee.
\]
Next, in Lemma~\ref{lemma 7.6} we showed that
\[
\nabla \cZ_n=(\lambda_{0,\Gr}-\lambda_0) + \phi(p^n)(\mu_{0,\Gr}-\mu_0).
\]
Moreover, since $\Sel^{\vee}_0(E/K_\infty)$ is a $\Lambda$-torsion module with Iwasawa invariants $\lambda_0$ and $\mu_0$.
In view of our hypothesis we know that
\[
\lambda_0=\mu_0=0.
\]
Finally, in Proposition~\ref{prop 7.8} we calculated
\[
\nabla (W_n^{\bullet})^\vee = \lambda_{0,\Gr}^W + \phi(p^n)\mu_{0,\Gr}^W - r' + r_\bullet.   
\]
The result is now immediate by combining all the formulae.
\end{proof}

\section{Constraints on Signed Selmer Coranks}
\label{both positive rank}

In this section, we prove the following main result.

\begin{theorem}
\label{rank bounds}
Let $\EC/\Q$ be an elliptic curve with good supersingular reduction at an odd prime $p$, with $a_p=0$.
Let $K$ be an imaginary quadratic field in which $p=\p \bar{\p}$, and let $K_\infty/K$ be the $\Z_p$-extension $\p$ totally ramified and $\bar{\p}$ unramified and inert.
Suppose further that
$H^2(G_S(K_\infty), \EC[p^\infty])=0$, that $\Sel_0(\EC/K)=0$, and that $\EC(K_v)[p]=0$ for all $v\in S$.
Assume also that $\Sha(\EC/K_n)[p^\infty]$ is finite for every $n$.
Writing $r_\pm = \operatorname{rank}_\Lambda \Sel^\vee_{\pm,\Gr}(\EC/K_\infty)$.
Then
\[
(r_+,r_-)\in \{(0,0),(1,0),(0,1)\}.
\]
\end{theorem}

{We prove the theorem by first ruling out the possibility that both signed Selmer groups have positive $\Lambda$-corank.
We then build on this argument to show that neither corank can exceed one.}

\begin{lemma}
\label{lemma: basic}
Assume that $\EC(K_v)[p^\infty]=0$ for every $v\in S$.
Then, for every $n\ge 0$, restriction induces isomorphisms
\[
\Sel_0(\EC/K_n) \xrightarrow{\;\sim\;}
\Sel_0(\EC/K_\infty)^{\Gamma_n} \quad \text{ and } \quad \Sel_{0,\Gr}(\EC/K_n)\xrightarrow{\;\sim\;}
\Sel_{0,\Gr}(\EC/K_\infty)^{\Gamma_n}.
\]
In particular, if $\Sel_0(\EC/K)=0$, then for every $n\ge0$
\[
\Sel_0(\EC/K_\infty)=0 \qquad \text{ and } \qquad \Sel_0(\EC/K_n)=0:
\]
\end{lemma}

\begin{proof}
It is straightforward to observe that $\EC(K_\infty)[p^\infty]=0$.
By inflation-restriction, we have 
\[
H^1(G_S(K_n), \EC[p^\infty]) \xrightarrow{\;\sim\;} H^1(G_S(K_\infty), \EC[p^\infty])^{\Gamma_n}.
\]
For the fine Selmer group, the local conditions are strict at every place in $S$, and the corresponding local restriction maps are injective.
Hence taking kernels gives
\[
\Sel_0(\EC/K_n) \simeq \Sel_0(\EC/K_\infty)^{\Gamma_n}.
\]
For $\Sel_{0,\Gr}$, the same argument applies at all places except $\bar{\p}$.
At $\bar{\p}$, we can use Lemma~\ref{isomorphis-ordinary} to obtain exact control of the Greenberg quotient.
This yields
\[
\Sel_{0,\Gr}(\EC/K_n) \simeq \Sel_{0,\Gr}(E/K_\infty)^{\Gamma_n}.
\]
If now we further assume that $\Sel_0(\EC/K)=0$, then $\Sel_0(\EC/K_\infty)^\Gamma=0$.
A nonzero discrete $p$-primary module with continuous action of the pro-$p$ group $\Gamma$ has nonzero $\Gamma$-invariants.
Hence
\[
\Sel_0(\EC/K_\infty)=0.
\]
In particular, $\Sel_0(\EC/K_n)=0$ for every $n$.
\end{proof}

{We next assume that both signed Selmer groups have positive $\Lambda$-corank and study the resulting constraints on the Mordell--Weil groups.
The first consequence is the surjectivity of localization at the ramified prime.}

\begin{lemma}
\label{psin surjective}
Suppose that $\Sha(\EC/K_n)[p^\infty]$ is finite for every $n$, and that both $\Sel_{\pm,\Gr}(\EC/K_\infty)$ are of positive $\Lambda$-corank.
Then for every $n\geq 0$, the localization map\footnote{This is the same map introduced in \eqref{psin defi}}  is surjective:
\[
\psi_n\colon \EC(K_n)\otimes \Q_p/\Z_p\to \EC(K_{n,\p})\otimes \Q_p/\Z_p.
\]
\end{lemma}

\begin{proof}
By Lemma~\ref{local mult one} each $V_k$, $0\leq k \leq n$ occurs with multiplicity one in $\EC(K_{n,\p})\otimes \Q_p$.
We show that $V_k$ occurs in $\EC(K_k)\otimes\Q_p$ for every $k$.

Set $\epsilon_k$ to be the sign for which $\Phi_k(T+1)\mid \omega_k^{\epsilon_k}$.
Since $\Sel_{\epsilon_{k}}(\EC/K_\infty)^\vee = X^{\epsilon_k}$ has positive rank, we observe that $X^{\epsilon_k}/\omega_k^{\epsilon_k}X^{\epsilon_k}$ has a non-zero $\Phi_k(T+1)$-constituent.
By Theorem~\ref{control}, it follows that $\Sel^{\vee}_{\epsilon_k,\Gr}(\EC/K_k)$ has a non-zero $\Phi_k(T+1)$-piece.
Since $\Sha(\EC/K_k)[p^\infty]$ is finite and $\Sel_{\epsilon_k,\Gr}(\EC/K_k) \subseteq \Sel(\EC/K_k)$, we note that the same $\Phi_k(T+1)$-constituent occurs in $\EC(K_k)\otimes \Q_p$.
We may now write
\[
\EC(K_n) \otimes \Q_p \simeq \bigoplus_{k=0}^n V_k^{e_k} \text{ where }e_k\geq 1.
\]
Consider the rational map $\widetilde{\psi}_n : \EC(K_n)\otimes \Q_p \to \EC(K_{n,\p})\otimes \Q_p$.
This map respects the Galois action.
For a fixed $k\leq n$, if we choose a global $V_k$-component, the restriction of $\widetilde{\psi}_n$ to $V_k$ is non-zero.
Since $V_k$ is irreducible over $\Q_p$ and occurs with multiplicity one in the local representation, the restriction of $\widetilde{\psi}_n$ maps onto the unique local copy of $V_k$.
The image of $\widetilde{\psi}_n$ contains $V_k$ for all $k\leq n$, so the rational map is surjective.

The cokernel of the integral map $\EC(K_n)\otimes \Z_p \to \EC(K_{n,\p})\otimes \Z_p$ is finite.
Tensoring with $\Q_p/\Z_p$ proves the desired surjectivity of $\psi_n$.
\end{proof}

Using the Kummer map, regard $\EC(K_n)\otimes \Q_p/\Z_p \subseteq \Sel(\EC/K_n)$.
Let $x\in \Sel(\EC/K_n)$, the localization at $\p$ lies in $\EC(K_{n,\p})\otimes \Q_p/\Z_p$.
Surjectivity of $\psi_n$ allows us to choose $y\in E(K_n)\otimes \Q_p/\Z_p$ such that 
\[
\loc_{\p}(x) = \psi_{n}(y) = \loc_{\p}(y).
\]
Equivalently, $\loc_{\p}(x-y)=0$.
Since $y$ is a global Mordell--Weil class, it satisfies the usual local Selmer conditions at every other place.
Hence $x-y$ still satisfies the Greenberg condition at $\bar{\p}$ and the usual conditions away from $p$.
Thus $x-y\in \Sel_{0,\Gr}(\EC/K_n)$.
Writing $x= (x-y) + y$, we conclude that
\[
\Sel(\EC/K_n)=\Sel_{0,\Gr}(\EC/K_n)+\EC(K_n)\otimes \Q_p/\Z_p.
\]
This is not necessarily a direct sum.
The intersection is precisely $W_n^0 = \Sel_{0,\Gr}(\EC/K_n)\cap (\EC(K_n)\otimes \Q_p/\Z_p)$.
Hence
\begin{equation}
\label{sha as quotient}
\Sha(\EC/K_n)[p^\infty] \simeq \frac{\Sel_{0,\Gr}(\EC/K_n)}{W_n^0}.
\end{equation}

We now turn to compact Iwasawa cohomology.
The next two results provide the injectivity and local duality properties needed to analyze the global localization maps.

\begin{proposition}
\label{compact fine localization kernel}
Under the hypotheses Lemma~\ref{lemma: basic}, and assuming $\Sel_0(\EC/K)=0$, the compact fine localization kernel
\[
\ker\left(
H^1(G_S(K_n),T_{\EC})
\longrightarrow
\bigoplus_{v\in S} H^1(K_{n,v},T_{\EC})
\right) = 0 \text{ for all } n\geq 0.
\]
\end{proposition}

\begin{proof}
Let $x\in H^1(G_S(K_n), T_{\EC})$ have trivial localization at every $v\in S$.
Reducing modulo $p^k$, the class $x$ gives $x_k\in H^1(G_S(K_n), \EC[p^k])$ whose localization is trivial at every place.
Thus $x_k$ lies in the fine $\EC[p^k]$-Selmer group.
Because
\[
\EC(K_n)[p^\infty]=0 \qquad \text{ and } \qquad
\EC(K_{n,v})[p^\infty]=0
\]
for every $v\in S$, the natural maps
\[
H^1(G_S(K_n), \EC[p^k]) \longrightarrow H^1(G_S(K_n), \EC[p^\infty])
\]
and
\[
H^1(K_{n,v}, \EC[p^k]) \longrightarrow H^1(K_{n,v}, \EC[p^\infty])
\]
are injective.
Thus, the fine $\EC[p^k]$-Selmer group embeds into $\Sel_0(\EC/K_n) = 0$.
Hence $x_k=0$ for every $k$.
Passing to the inverse limit over $k$ gives $x=0$.
Therefore the compact fine localization kernel is trivial.
\end{proof}

\begin{lemma}
\label{global reciprocity}
Assume that $\EC(K_{v})[p^\infty]=0$ for every $v\in S$, and let $F=\operatorname{Frac}(\Lambda)$, i.e., the fraction field of $\Lambda$.
{Let $\iota$ denote the involution of $\Lambda$ determined by $\iota(\gamma) = \gamma^{-1}$.}
At the prime $\bar{\p}$, the local Iwasawa cohomology $H_{\bar{\p}} = H^1_{\Iw}(K_{\infty,\bar{\p}}, T_{\EC})\otimes_\Lambda F$ is a two-dimensional $F$-vector space equipped with a non-degenerate $F$-valued $\iota$-sesquilinear pairing 
\[
\langle\ ,\ \rangle_{F,\bar{\p}} : H_{\bar{\p}} \times H_{\bar{\p}} \longrightarrow F.
\]
Write 
\[
H^1_{\Gr}(K_{\infty,\bar{\p}},T_{\EC}) = \varprojlim_n H^1_{\Gr}(K_{n,\bar{\p}},T_{\EC}) = \varprojlim_n (\EC(K_{n,\bar{\p}}) \otimes \Z_p).
\]
The Greenberg condition subspace $L_{\bar{\p}} := H^1_{\Gr}(K_{\infty,\bar{\p}},T_{\EC}) \otimes_\Lambda F$ is a one-dimensional self-annihilating subspace; i.e., $L_{\bar{\p}}^\perp=L_{\bar{\p}}$.
Finally, if $x,y\in H^1_{\Iw}(T_{\EC})\otimes_\Lambda F$ such that $\loc_{\p}(x)=0$, then
\[
\langle\loc_{\bar{\p}}(x),\loc_{\bar{\p}}(y)\rangle_{F,\bar{\p}} =0.
\]    
Here the localization maps are understood after scalar extension to $F$.
\end{lemma}

\begin{proof}
In view of our assumption, we know that $\EC(K_{n,v})[p^\infty]=0$ for every finite layer $K_n$ and every $v\in S$.

{At each finite level we have the Weil pairing $w_{p^k}: \EC[p^k] \times \EC[p^k] \to \mu_{p^k}$.
Taking inverse limits we get a pairing $w: T_{\EC} \times T_{\EC} \to \Z_p(1)$.
The Weil pairing induces a Galois-equivariant identification $T_{\EC}\simeq T_{\EC}^*(1)$, where $T_{\EC}^*= \operatorname{Hom}_{\Z_p}(T_{\EC},\Z_p)$ denotes the linear dual.
Thus, the Perrin--Riou pairing between the Iwasawa cohomology of a representation and its Tate dual specializes to a pairing between two copies of $H^1_{\Iw}(K_{\infty,\bar{\p}},T_{\EC})$; see \cite[Section~1.5]{ponsinet2020structure}.
For convenience of the reader, we write this pairing a little more explicitly.
Taking cup products and applying the local invariant map gives
\[
\langle \; , \; \rangle_{n, \bar{\p}} : H^1(K_{n,\bar{\p}}, T_{\EC}) \times H^1(K_{n,\bar{\p}}, T_{\EC}) \longrightarrow H^2(K_{n,\bar{\p}}, \Z_p(1)) \simeq \Z_p.
\]
For $x=(x_n)$ and $y=(y_n)$ in $H^1_{\Iw}(K_{\infty, \bar{\p}}, T_{\EC})$, define 
\[
\langle x,y\rangle_{\Iw, \bar{\p}} = \varprojlim_n \sum_{\sigma\in\Gal(K_n/K)}
\langle x_n,\sigma y_n\rangle_{n, \bar{\p}}\,\sigma^{-1}.
\]
}
The pairing is compatible with corestriction and the natural projections of the group rings; it is $\iota$-linear (where $\iota(\sigma) = \sigma^{-1}$) in the first variable and linear in the second.
The inverse-limit analogue of ordinary local Tate duality implies that, after tensoring with $F$, the pairing $\langle\ ,\ \rangle_{F,\bar{\p}}$ is non-degenerate.

The Greenberg local condition at $\bar{\p}$ is the local Kummer image $H^1_{\Gr}(K_{n,\bar{\p}},T_{\EC}) = \EC(K_{n,\bar{\p}}) \otimes \Z_p$.
By local Tate duality, the image of the $p^k$-Kummer map is its own annihilator under the pairing induced by the Weil pairing; see \cite[Lemma~2.4]{fisher2003cassels}, applied with $\phi=\widehat{\phi}=[p^k]$).
By compatibility of the Kummer map with local Tate duality \cite[Proposition~2.1]{fisher2003cassels}, the cup-product pairing vanishes on any two local Kummer classes.
Since the Kummer subgroup is Galois-stable, the equivariant pairing also vanishes on this subgroup.
Passing to inverse limits shows that the compact Greenberg condition is isotropic (i.e, $\langle x,y \rangle_{F, \bar{\p}}=0$ for all $x,y\in L_{\bar{\p}}$ equivalently $L_{\bar{\p}} \subseteq L^\perp_{\bar{\p}}$).
Hence, $L_{\bar{\p}}$ is isotropic for the Iwasawa pairing.
Since $L_{\bar{\p}}$ is one-dimensional and the ambient space is two-dimensional with a non-degenerate pairing, we obtain
$L_{\bar{\p}}^\perp=L_{\bar{\p}}$.
If $v\nmid p$, the torsion-vanishing hypothesis gives 
\[
H^0(K_{n,v},T_{\EC})=0, \qquad \text{ and } \qquad H^2(K_{n,v},T_{\EC})=0
\]
by local Tate duality.
The local Euler characteristic formula then shows that $H^1(K_{n,v},T_{\EC})$ has $\Z_p$-rank zero.
The corresponding local Iwasawa cohomology must be $\Lambda$-torsion, and hence vanishes after tensoring with $F$.

Finally, the same construction defines local Perrin--Riou/Iwasawa pairings at all $v\in S$, summing over the primes above $v$.
By global reciprocity for cup products \cite[Theorem~8.1.17]{NSW08}, the sum of the local invariants of the cup product of two global cohomology classes vanishes.
Applying this at each finite level  and passing to inverse limits gives the asserted identity
\[
\sum_{v\in S} \langle\loc_v(x),\operatorname{loc}_v(y)\rangle_{F,v}=0
\]
for all $x,y\in H^1_{\Iw}(T_{\EC}) \otimes F$.
But at primes away from $p$, we have just shown that the relevant compact local Iwasawa cohomology vanishes (after tensoring with $F$).
Hence
\[
\langle\loc_{\p}(x),\loc_{\p}(y)\rangle_{F,{\p}} + \langle\loc_{\bar{\p}}(x),\loc_{\bar{\p}}(y)\rangle_{F,\bar{\p}}  =0. 
\]
If $\loc_{\p}(x)=0$, the first term vanishes, proving the final assertion.
\end{proof}

{We now combine the preceding results to show that simultaneous positive signed coranks force the global projection map at the unramified prime to vanish.}

\begin{proposition}
\label{proj 0}
Let
\[
\proj: H^1_{\Iw}(T_{\EC}) \longrightarrow \frac{H^1_{\Iw}(K_{\infty, \bar{\p}}, T_{\EC})}{H^1_{\Gr}(K_{\infty, \bar{\p}}, T_{\EC})} \simeq \Lambda
\]
be the localization at $\bar{\p}$ and let
\[
\Col^{\pm}:  H^1_{\Iw}(T_{\EC}) \longrightarrow \Lambda
\]
denote the two global Coleman maps at $\p$.
Assume that $\EC(K_v)[p^\infty]=0$ for every $v\in S$, $\Sel_0(\EC/K)=0$, and that both $\Sel^{\vee}_{\pm,\Gr}(\EC/K_\infty)$ have positive $\Lambda$-rank.
Then $\proj=0$.
\end{proposition}

\begin{proof}
For ease of notation write $V = H^1_{\Iw}(T_{\EC}) \otimes_{\Lambda} F$.
By Poitou--Tate, together with the vanishing of $\Sel^\vee_{0}(\EC/K_\infty)$, the two signed dual Selmer groups are the cokernels of
\[
(\Col^\pm, \proj): H^1_{\Iw}(T_{\EC}) \longrightarrow\varprojlim_n\left(H^1(G_S(K_n),T_{\EC})\to \frac{H^1(K_{n,\p},T_{\EC})}{H^1_\bullet(K_{n,\p},T_{\EC})}\times\frac{H^1(K_{n,\bar{\p}},T_{\EC})}{\EC(K_{n,\bar{\p}})\otimes \Z_p} \right)\cong \Lambda^2.
\]
After tensoring with $F$, positivity of their $F$-dimensions implies that each map
\[
(\Col^\pm, \proj) : V\longrightarrow F^2
\]
cannot be surjective and has rank at most one.

Suppose, for contradiction, that $\proj\neq0$.
Then each map has rank exactly one, since its second component is non-zero.
Therefore
\[
\Col^+ = c_+ \proj \qquad \text{ and } \qquad \Col^-= c_- \proj
\]
for some $c_\pm\in F$ (possibly 0).
Choose $0\neq v \in \ker(\proj: V \to F)$.
Then 
\[
\Col^{\pm}(v) = c_{\pm}\proj(v)=0.
\]
This means $\loc_{\p}(v)\in \ker(\Col^{+}) \cap \ker(\Col^{-})$.
The local kernels are exactly the signed compact local conditions (this essentially follows from \eqref{from kim 3.7-9})
\[
\ker(\Col^\pm)=H^1_\pm(K_{\infty,\p},T_{\EC}).
\]

By Proposition~\ref{kim prop} the signed local conditions $\mathcal{E}^\bullet = \varinjlim_n (\widehat{\EC^\bullet}(K_{n,\p}) \otimes \Q_p/\Z_p)$ each have $\Lambda$-corank one.
By Lemma~\ref{decomposition} their 
The appropriate analogue of the short exact sequence in Lemma~\ref{decomposition} shows that $\mathcal{E}^+ + \mathcal{E}^-=\EC(K_{\infty,\p})\otimes \Q_p/\Z_p$ has $\Lambda$-corank two.
Its dual is $H^1_+(K_{\infty,\p},T_{\EC})\cap H^1_-(K_{\infty,\p},T_{\EC})$.
As $H^1(K_{\infty,\p},\EC[p^\infty])$ is of $\Lambda$-corank $2$, we obtain
\[
\left( H^1_+(K_{\infty,\p},T_{\EC})\cap H^1_-(K_{\infty,\p},T_{\EC})\right) \otimes F =0.
\]
In particular, $\loc_{\p}(v) =0$ in $H^1_{\Iw}(K_{\infty, \p}, T_{\EC}) \otimes F$.
Also $\proj$ is the composition
\[
V \xrightarrow{\loc_{\bar{\p}}} H^1_{\Iw}(K_{\infty,\bar{\p}},T_{\EC})\otimes_\Lambda F
\longrightarrow \frac{H^1_{\Iw}(K_{\infty,\bar{\p}},T_{\EC})}
{L_{\bar{\p}}} \otimes_\Lambda F.
\]
Since $v\in \ker(\proj)$, we have $\loc_{\bar{\p}}(v)\in L_{\bar{\p}}$.

\noindent \textit{Claim: $\loc_{\bar{\p}}(v)\neq0$.}

\noindent \textit{Justification:}
We showed previously that the localization at $\p$ is zero, while for every $w\nmid p$ the local Iwasawa cohomology is $\Lambda$-torsion and hence vanishes after tensoring with $F$.
If $\loc_{\bar{\p}}(v)=0$, then $v$ lies in
\[
\ker\left(\loc:
H^1_{\Iw}(T_{\EC})\otimes_\Lambda F \longrightarrow \bigoplus_{w\in S} H^1_{\mathrm{Iw}}(K_{\infty,w},T_{\EC})\otimes_\Lambda F
\right).
\]
Since $F$ is flat over $\Lambda$, this kernel is the tensor product with $F$ of the compact fine localization kernel, which is zero by hypothesis (and Proposition~\ref{compact fine localization kernel}).
This contradicts $v\neq0$.
This proves the claim.

Set $\loc_{\bar{\p}}(v)=x\neq 0$.
For every $w\in V$, we use Lemma~\ref{global reciprocity} and our previous discussion to obtain
\[
\langle x, \loc_{\bar{\p}}(w) \rangle_{F, \bar{\p}} =0.
\]
Thus $\loc_{\bar{\p}}(V) \subseteq x^{\perp} = L_{\bar{\p}}$. Indeed $x^{\perp}$ is a one dimensional $F$-subspace of $H_{\bar{\p}}$, that contains $L_{\bar{p}}$.
Thus, it has to be equal to $L_{\bar{p}}$.
But this means $\proj = 0$ and this contradicts the assumption.
\end{proof}

We can now complete the proof of the main result.
The vanishing of the projection map first determines the Mordell--Weil ranks at finite levels, leading to a contradiction if both signed coranks are positive.

\begin{proof}[Proof of Theorem~\ref{rank bounds}]
Suppose that $r_+>0$ and $r_->0$.
By Proposition~\ref{proj 0}, the projection map at the unramified prime is 0.
The inverse-limit version of \eqref{d}, together with $\Sel_0(\EC/K_\infty)=0$, gives an exact sequence
\[
H^1_{\Iw}(T_{\EC}) \xrightarrow{\proj} \frac{H^1_{\Iw}(K_{\infty,\bar{\p}},T_{\EC})}{H^1_{\Gr}(K_{\infty,\bar{\p}},T_{\EC})} \longrightarrow
\Sel_{0,\Gr}(\EC/K_\infty)^\vee \longrightarrow 0.
\]
Since $\proj=0$ and the middle term is free of $\Lambda$-rank one, we obtain
\[
\Sel_{0,\Gr}(\EC/K_\infty)^\vee\simeq\Lambda.
\]
It is immediate from Lemma~\ref{lemma: basic} that $\Sel_{0,\Gr}(\EC/K_n) \simeq (\Q_p/\Z_p)^{p^n}$ for all $n\geq 0$.

We have shown in Lemma~\ref{psin surjective} that the map $\psi_n$ is surjective.
Moreover, we know from \eqref{sha as quotient} that
\[
\Sha(\EC/K_n)[p^\infty] \simeq \frac{\Sel_{0,\Gr}(\EC/K_n)}{W_n^0}.
\]
The numerator is divisible from our above discussion and hence the quotient is divisible.
Finiteness implies that it must be 0.
In particular, 
\[
\cork_{\Z_p} \Sel_{0,\Gr}(\EC/K_n)= \cork_{\Z_p} W_n^0 = p^n.
\]
By definition and \eqref{psin defi}, we know
\[
W_n^0 = \Sel_{0,\Gr}(\EC/K_n) \cap
\left(\EC(K_n)\otimes\Q_p/\Z_p\right) = \ker\left(\EC(K_n)\otimes\Q_p/\Z_p \longrightarrow
\EC(K_{n,\p})\otimes\Q_p/\Z_p\right) = \ker(\psi_n).
\]
We have a short exact sequence
\[
0 \longrightarrow W_n^0 \longrightarrow \EC(K_n)\otimes\Q_p/\Z_p \longrightarrow
\EC(K_{n,\p})\otimes\Q_p/\Z_p \longrightarrow 0.
\]
Thus,
\[
\rk_{\Z_p} \EC(K_n) = \cork W_n^0 + \cork_{\Z_p} (\EC(K_{n,\p})\otimes\Q_p/\Z_p) =2p^n. 
\]
By Lemma~\ref{glob mult} we know that every $V_m$ must in fact occur with multiplicity exactly two in $\EC(K_n)\otimes \Q_p$.

Now let $n\gg0$, and let $\bullet\in \{\pm\}$ be such that $\Phi_n(1+T)\mid\omega_n^\bullet$.
Since $\EC$ has good supersingular reduction, the formal group and the full local Mordell--Weil group have the same rational representation.
By Proposition~\ref{pro:control} and Lemma~\ref{local mult one}, whenever $\Phi_n(1+T)\mid\omega_n^\bullet$, the $V_n$-component of $\EC(K_{n,\p})\otimes\Q_p$ is contained in $\widehat{\EC}^{\bullet}(K_{n,\p})\otimes\Q_p$.
Hence the two global copies of $V_n$ contribute to $\Sel_{\bullet,\Gr}(\EC/K_n)[\omega_n^\bullet]$.
By Control Theorem \ref{control}, the quotient $\Sel^\vee_{\bullet, \Gr}(\EC/K_\infty)/\omega_n^\bullet$ therefore has the same $V_n$ contribution with multiplicity $2$.
For $n\gg0$, the torsion submodule of $\Sel^\vee_{\bullet, \Gr}(\EC/K_\infty)$ contributes no $\Phi_n$-factor, so this multiplicity is exactly $r_\bullet$.
Thus $r_\bullet=2$.
Since both parities occur arbitrarily far up the tower, we obtain
\[
r_+=r_-=2.
\]

To summarize, we have show that if both $r_{\pm}$ are positive, they must be both equal to $2$.
Next, we show that this is not possible.
We have seen in the proof of Proposition~\ref{proj 0} that
\[
r_\bullet = \rk_{\Lambda} \Sel^\vee_{\bullet, \Gr}(\EC/K_\infty) = \dim_F ( \Sel^\vee_{\bullet, \Gr}(\EC/K_\infty)\otimes_\Lambda F) = \dim_F (\coker(\Col^\bullet, \proj)).
\]
Hence $r_+=r_-=2$ implies
\[
\Col^+=\Col^-=\proj=0
\]
on $V=H^1_{\Iw}(T_{\EC})\otimes_\Lambda F$.
The first two equalities imply that localization at $\p$ vanishes and 
the last implies that localization at $\bar{\p}$ takes values in the one-dimensional Greenberg line $L_{\bar{\p}}$.
Since the local Iwasawa cohomology away from $p$ vanishes after tensoring with $F$ and we know that $\ker(\loc: V \to \oplus_{v\in S} H^1_{\Iw}(K_{\infty,v}, T_{\EC})) \otimes F$ is trivial, 
we obtain an injection
\[
V\hookrightarrow L_{\bar{\p}},
\]
contradicting $\dim_F V=2$ and $\dim_F L_{\bar{\mathfrak p}}=1$.
Thus $r_+$ and $r_-$ cannot both be positive.

From above, we know that $r_\bullet \leq 2$. 
If, say, $r_+=2$, then $(\Col^+,\proj)=0$, so in particular $\proj=0$.
Consequently
\[
\rk_F(\Col^-,\proj)\le 1,
\]
and hence $r_-\ge1$, contradicting the preceding paragraph.
The same argument with the signs reversed shows that $r_\pm\neq2$.
This completes the proof.
\end{proof}

\begin{corollary}
Keep the assumptions of Theorem \ref{rank bounds}.
Then $\Sel(\EC/K_\infty)$ has $\Lambda$-corank $1$.
\end{corollary}

\begin{proof}
By Theorem~\ref{rank bounds}, at least one of the two signed Selmer groups is $\Lambda$-torsion.
Fix $\bullet\in \{\pm\}$ such that $\Sel_{\bullet, \Gr}(\EC/K_\infty)$ is $\Lambda$-cotorsion.
In view of the hypotheses, the Poitou--Tate sequence is
\begin{multline*}
0\longrightarrow \Sel_{\pm,\Gr}(\EC/K_\infty) \longrightarrow H^1(G_S(K_\infty),\EC[p^\infty]) \longrightarrow \left(\bigoplus_{v\in S \setminus S_p} J_v(\EC/K_\infty)\right)\oplus\left( \bigoplus_{v\in S_p} \mathcal{J}_{v}(\EC/K_\infty)\right) \\ \longrightarrow  \mathfrak{S}_{\pm,\Gr}(\EC/K_\infty)^\vee \longrightarrow 0.
\end{multline*}
We have shown previously in the proof of Theorem~\ref{rank-condition} that $\Sel_{\bullet,\Gr}(\EC/K_\infty)$ is $\Lambda$-cotorsion if and only if $\mathfrak{S}_{\bullet,\Gr}(\EC/K_\infty)=0$. 
Therefore, the global-to-local map defining $\Sel_{\bullet,\Gr}(\EC/K_\infty)$ is surjective.
In particular, the localization map
\[
H^1(G_S(K_\infty),E[p^\infty]) \longrightarrow \frac{H^1(K_{\infty,\bar{\p}}, \EC[p^\infty])}{\EC(K_{\infty,\bar{\mathfrak p}})\otimes\Q_p/\Z_p}.
\]
is surjective.
By Proposition~\ref{pro:control} we know that the target is $\Lambda$-cofree of corank 1.
On the other hand, the source has $\Lambda$-corank 2.
The kernel of this localization map is $\Sel_{\emptyset, \Gr}(\EC/K_\infty)$ and must have $\Lambda$-corank 1.
As $\Sel_{\emptyset,\Gr}(\EC/K_\infty)=\Sel(\EC/K_\infty)$ the claim follows.
\end{proof}

\bibliographystyle{amsalpha}
\bibliography{references}

\end{document}